\documentclass[11pt]{amsart}
\usepackage[a4paper,margin=27mm]{geometry}
\usepackage[T1]{fontenc}
\usepackage{lmodern,amsmath,amssymb,amsthm,mathtools,mathrsfs}
\usepackage{enumitem,microtype}
\usepackage[colorlinks=true,linkcolor=blue!45!black,citecolor=blue!45!black,urlcolor=blue!45!black]{hyperref}
\usepackage{xcolor}
\hypersetup{pdftitle={Dihedral angle variations and local rigidity of hyperbolic discrete conformal structures on 3-dimensional manifolds},pdfauthor={Xu Xu and Chao Zheng}}
\allowdisplaybreaks[2]
\setlist[enumerate]{itemsep=3pt,topsep=4pt}
\newtheorem{theorem}{Theorem}[section]
\newtheorem{lemma}[theorem]{Lemma}
\newtheorem{proposition}[theorem]{Proposition}
\theoremstyle{definition}
\newtheorem{definition}[theorem]{Definition}
\newtheorem{remark}[theorem]{Remark}
\newtheorem*{remark*}{Remark}
\newtheorem{example}[theorem]{Example}
\newtheorem{corollary}[theorem]{Corollary}
\newtheorem{convention}[theorem]{Convention}

\newcommand{\R}{\mathbb R}
\newcommand{\T}{\mathcal T}
\newcommand{\calF}{\mathcal F}
\newcommand{\calK}{\mathcal K}
\newcommand{\diag}{\operatorname{diag}}
\newcommand{\adj}{\operatorname{adj}}
\newcommand{\Hess}{\operatorname{Hess}}
\newcommand{\Vol}{\operatorname{Vol}}
\newcommand{\arcosh}{\operatorname{arcosh}}
\newcommand{\arsinh}{\operatorname{arsinh}}
\newcommand{\frA}{\mathfrak A}
\newcommand{\frB}{\mathfrak B}

\begin{document}

\title[Variations and rigidity of hyperbolic discrete conformal structures]{Variations and rigidity of hyperbolic discrete conformal structures on 3-manifolds}
\author{Xu Xu}

\date{\today}

\address{School of Mathematics and Statistics, Wuhan University, Wuhan 430072, P.R. China} \email{xuxu2@whu.edu.cn}

\author{Chao Zheng}
\address{Beijing International Center for Mathematical Research, Peking University, Beijing 100871, P.R. China}
\email{czheng@whu.edu.cn}



\begin{abstract}
In \cite{Glickenstein JDG}, Glickenstein introduced an axiomatic framework for discrete conformal structures on piecewise flat 3-dimensional manifolds. 
He derived a variational identity for the dihedral angles of a Euclidean tetrahedron and established local rigidity of combinatorial scalar curvature under appropriate geometric assumptions.
In this paper, we investigate the analogous rigidity problem for hyperbolic discrete conformal structures on piecewise hyperbolic 3-dimensional manifolds.
We derive explicit formulas for the variation of dihedral angles under discrete conformal deformations, including the cases that dual center vectors are hyperbolic, spacelike or lightlike.
Furthermore, we establish a diagonal identity for the variations of dihedral angles of a compact hyperbolic tetrahedron, 
which may be regarded as the hyperbolic counterpart to Glickenstein's variational identity in the Euclidean setting.
This yields local rigidity of combinatorial scalar curvature, and both infinitesimal and local rigidity of edge curvature.
\end{abstract}
\maketitle
\enlargethispage{3pt}

\section{Introduction}

\subsection{Background}

Discrete conformal geometry studies piecewise constant curvature metrics on triangulated manifolds, 
whose edge lengths depend on parameters assigned to vertices.  
A central problem in the field is whether the associated curvatures determine these parameters locally or globally.

In dimension two, Colin de Verdi\`ere \cite{de} developed a variational framework for circle packings. 
Thurston's circle packing theory, including the Koebe--Andreev--Thurston theorem, provided a geometric foundation for subsequent work.
For a fixed triangulation with prescribed nonobtuse intersection angles, Thurston's circle packing metrics are uniquely determined by their combinatorial Gaussian curvatures, up to scaling in the Euclidean case, and uniquely in the hyperbolic case; see \cite{Thurston}. 
An alternative class of discrete conformal structures, called vertex scaling, in which edge lengths are scaled by parameters at their endpoints, was introduced by Luo \cite{Luo 1} for piecewise flat metrics. 
Bobenko--Pinkall--Springborn \cite{BPS} later connected this vertex scaling theory and its variational principles to ideal hyperbolic polyhedra. They further introduced vertex scalings for piecewise hyperbolic and spherical metrics.
From a Riemannian geometry perspective, Glickenstein \cite{Glickenstein JDG} gave the first axiomatic formulation of general discrete conformal structures on piecewise flat surfaces. 
Glickenstein--Thomas \cite{GT} extended this axiomatic framework to piecewise hyperbolic and spherical surfaces, derived angle variation formulas, and studied the classification of discrete conformal structures  on surfaces. 
Zhang--Guo--Zeng--Luo--Yau--Gu \cite{ZGZLYG} also gave the same classification of discrete conformal structures on surfaces using 3-dimensional hyperbolic geometry.
Recently, Xu--Zheng \cite{XZ MRL} completed this classification by including additional hyperbolic and spherical families. 
For general Euclidean and hyperbolic discrete conformal structures, Xu \cite{Xu 1} further established global rigidity under some structure conditions. 

In dimension three, curvature is naturally concentrated along edges of the triangulation. 
Regge's action \cite{Regge} and its discrete Hilbert--Einstein formulation relate angle deficits to variations in edge lengths, providing the foundational discrete analogue of smooth Einstein--Hilbert theory. 
Tangential sphere packings constitute a canonical family of such discrete conformal structures. 
Cooper--Rivin \cite{CR} introduced a combinatorial scalar curvature defined via solid angle deficits, and proposed a corresponding rigidity conjecture. 
Xu \cite{Xu JDG} later proved the associated global rigidity theorem: a tangential sphere packing is uniquely determined by its combinatorial scalar curvature, up to scaling in the Euclidean case and uniquely in the hyperbolic case. 
For Thurston's sphere packings with prescribed nonobtuse intersection angles, He--Xu \cite{He-Xu} established local rigidity in the Euclidean case, 
while He--Xu--Zheng \cite{HXZ} proved the analogous result in the hyperbolic case.

Turning to general discrete conformal structures on 3-dimensional manifolds, Glickenstein \cite{Glickenstein JDG} pioneered an axiomatic framework for piecewise flat 3-dimensional manifolds. 
He expressed the variations of dihedral angle in terms of dual geometric data and computed the second variation of the Einstein--Hilbert functional. 
Building on this framework, Thomas developed the axiomatic theory of discrete conformal structures on piecewise hyperbolic 3-manifolds in his PhD thesis \cite{Thomas}. 
He constructed the associated duality structures, derived variation formulas for dihedral angles, and computed both the first and second variations of the Hilbert--Einstein functional.
Crucially, Thomas's three-dimensional geometric angle formulas rely on the assumption that all dual centers of subsimplices (edges, faces, and the tetrahedron itself) lie inside hyperbolic space. 
His local convexity criterion additionally requires positive signed dual heights, acute faces, a comparison inequality involving partial edge lengths and face angles, and non-negative edge curvature; see \cite[Proposition 38]{Thomas}. 
We refer to the set of admissible parameters for which all dual centers of subsimplices correspond to genuine points in hyperbolic space as the \textit{real-center domain}; see (\ref{eq:thomas-center-domain}) for a precise definition. 
On this domain, all partial edge lengths and signed face heights are real-valued and correspond to actual hyperbolic distances along normal directions. 
Notably, Thomas's angle variation formulas were originally derived and verified only within this restricted regime. 
In this paper, we provide a precise algebraic characterization of the real-center domain, and compares our formulas with Thomas's three-dimensional formulas. Please refer to Section \ref{sec:thomas-comparison}.

This paper has two primary objectives. 
First, we derive the variation formula of dihedral angle directly from Gram matrices on the admissible space, including regimes where some center vectors are hyperbolic, spacelike or lightlike, thus going beyond the real-center restriction of Thomas's work. 
On the real-center domain, we identify the matrix coefficients with partial edge lengths and signed heights, thereby recovering Thomas's formulas as special cases. 
More importantly, we establish a diagonal identity, which relates its diagonal entries to its off-diagonal entries. 
This identity is not specific to the discrete conformal structures defined by the edge-length formula \eqref{eq:length}. 
It also holds for general discrete conformal structures defined in Thomas's axiomatic framework on 3-dimensional manifolds.
Under the first-derivative condition of Theorem \ref{thm: new2}, it further holds for general discrete conformal structures on 3-dimensional manifolds, without any prescribed edge-length formula, real dual centers or signed heights. 
Second, we exploit this identity to prove rigidity. 
Under the hypotheses of nonnegative heights or nonpositive face cofactors, 
it combines with the sign of the off-diagonal entries to yield the negative definiteness of the Jacobian, which further yields the local rigidity of combinatorial scalar curvature and the infinitesimal and local rigidity of edge curvature.


\subsection{Main results}

Let $(\mathcal M,\T)$ be a finite simplicial triangulation of a connected oriented closed 3-dimensional manifold, with vertex, edge, face and tetrahedron sets $V,E,F,T$. 
In a tetrahedron $\sigma=\{1,2,3,4\}$, the indices $i,j,k,l$ denote distinct vertices unless otherwise specified.

\begin{definition}\label{def:metric}
Fix vertex weights $\varepsilon:V\to\{0,1\}$ and edge weights $\eta:E\to\R$ with $\eta_{ij}=\eta_{ji}$.
A parameter $f\in\R^V$ defines an
\emph{admissible hyperbolic discrete conformal metric} on $(\mathcal M,\T,\varepsilon,\eta)$ if the lengths
\begin{equation}\label{eq:length}
\ell_{ij}=\arcosh\!\left(\sqrt{(1+\varepsilon_i e^{2f_i})(1+\varepsilon_j e^{2f_j})}
+\eta_{ij}e^{f_i+f_j}\right)
\end{equation}
are positive and determine a nondegenerate compact hyperbolic tetrahedron on every $\sigma\in T$. 
We denote the set of admissible parameters by $\Omega\subseteq\mathbb R^V$.
\end{definition}

\begin{remark}
The edge length \eqref{eq:length} is a special case of the general discrete conformal structures introduced by Glickenstein--Thomas \cite{GT}, for which the weight $\varepsilon$ may take the value $-1$.
Here we exclude this case for simplicity, and admissibility is imposed on each tetrahedron.

If $\varepsilon\equiv1$ and $e^{f_i}=\sinh r_i$, then \eqref{eq:length} reduces to
$\cosh\ell_{ij}=\cosh r_i\cosh r_j+\eta_{ij}\sinh r_i\sinh r_j$.
The choice $\eta_{ij}=\cos\Phi_{ij}$, $0\le\Phi_{ij}\le\pi/2$, gives Thurston's hyperbolic sphere packings. 
In the case $\eta_{ij}=1$, this reduces to $\ell_{ij}=r_i+r_j$, which is the tangential sphere packings introduced by Cooper-Rivin \cite{CR}.
If $\varepsilon\equiv0$ and $\eta_{ij}>0$, then \eqref{eq:length} reduces to
$\sinh(\frac{\ell_{ij}}{2})=\sqrt{\frac{\eta_{ij}}{2}}\,e^{\frac{f_i+f_j}{2}}$, 
which is the hyperbolic vertex scaling introduced by Bobenko--Pinkall--Springborn \cite{BPS}. 
Formula~\eqref{eq:length} also permits different values of $\varepsilon$ at adjacent vertices.
\end{remark}

Throughout the paper, unless otherwise stated, the weights satisfy the following structure conditions
\begin{align}
\varepsilon_i\varepsilon_j+\eta_{ij}&>0 \qquad
 (\{i,j\}\in E),\label{eq:edgecondition}\\
\varepsilon_r\eta_{st}+\eta_{rs}\eta_{rt}&\ge0 \qquad
 (\{r,s,t\}\in F).\label{eq:facecondition}
\end{align}
Condition~\eqref{eq:edgecondition} ensures that the argument of $\arcosh$ in \eqref{eq:length} exceeds $1$, as shown in \eqref{eq:f23}. 
Condition~\eqref{eq:facecondition} is imposed at each of the three vertices of each face, and is used to determine coefficient signs in Section~\ref{sec:definiteness}.

Gluing these compact hyperbolic tetrahedra along the faces by isometries gives rise to a piecewise hyperbolic 3-dimensional manifold.
Its singularities are supported on the one-skeleton, and the curvature along an edge is measured by the dihedral-angle deficit.

\begin{definition}\label{Def: CRC}
Let $\ell: E\rightarrow(0,+\infty)$ be a hyperbolic discrete conformal metric on $(\mathcal M,\mathcal{T})$.
The edge curvature, or combinatorial Ricci curvature, of $\ell$ along the edge $\{i,j\}\in E$ is defined as
\begin{equation}\label{eq:edge-curvature}
K_{ij}=2\pi-\sum_{\sigma\in T:\,\{i,j\}\subseteq\sigma}
\beta_{ij}^{\sigma},
\end{equation}
where $\beta_{ij}^{\sigma}\in(0,\pi)$ is the interior dihedral angle along the edge $\{i,j\}$ in a tetrahedron $\sigma$, and the summation is taken over the tetrahedra with $\{i,j\}$ as a common edge.
\end{definition}

Besides the parameters $f_i$, we use the coordinates $x_i=\arsinh(e^{f_i})$ when $\varepsilon_i=1$ and $x_i=e^{f_i}$ when $\varepsilon_i=0$; see \eqref{eq:x}. 
The map $f\mapsto x$ is a diffeomorphism from $\R^V$ onto $(0,\infty)^V$.

Vertex curvatures are obtained by pairing the dihedral-angle deficits with the variation of edge lengths. 
As in the Euclidean theory of \cite{Glickenstein JDG} and the hyperbolic theory of \cite{Thomas}, this construction depends on the chosen vertex coordinates.

\begin{definition}\label{def:scalar-f}
The combinatorial scalar curvatures at a vertex $i\in V$ associated with the $f$- and $x$-coordinates are defined by
\begin{equation*}
\calK_i^{(f)}=\sum_{j\sim i}K_{ij}\frac{\partial \ell_{ij}}{\partial f_i},
\qquad
\calK_i^{(x)}=\sum_{j\sim i}K_{ij}\frac{\partial \ell_{ij}}{\partial x_i}.
\end{equation*}
\end{definition}

Both curvatures are the gradients of the Hilbert--Einstein functional in their respective coordinates. 
In Section~\ref{sec:thomas-comparison}, we show that $\frac{\partial \ell_{ij}}{\partial f_i}=\tanh d_{ij}$ on the real-center domain, where $d_{ij}$ is the partial edge lengths measured from $i$. 
Thus $\calK^{(f)}$ recovers Thomas's vertex curvature \cite[Definition~21]{Thomas}.
When $\varepsilon\equiv1$ and $\eta_{ij}=\cos\Phi_{ij}\in[0,1]$, $x_i$ is the sphere radius and $\calK^{(x)}$ is the curvature used by He--Xu--Zheng for Thurston's sphere packings in \cite[Definition~1.3]{HXZ}.
The relation $\calK_i^{(f)}=\frac{dx_i}{df_i}\calK_i^{(x)}$ contributes a diagonal term when differentiated, as made explicit in \eqref{eq:Hessian-coordinate-change}.
Consequently, the corresponding rigidity statements must therefore distinguish these scalar curvature maps.

\begin{theorem}\label{thm:scalar_rigidity}
Let $(\mathcal M,\T)$ be a finite simplicial triangulation of a connected oriented closed 3-dimensional manifold, with weights $\varepsilon:V\to\{0,1\}$ and $\eta:E\to\R$ satisfying \eqref{eq:edgecondition} and \eqref{eq:facecondition}.
Let $f^*\in\Omega$.
Suppose that each tetrahedron satisfies at least one of the following conditions at $f^*$:
\begin{enumerate}
\item[(i)] All its dual centers lie in hyperbolic space, and its signed edge-to-face and face-to-tetrahedron heights are nonnegative (equivalently, it satisfies the generalized well-centered condition in Remark~\ref{rem:generalized-well-centered});
\item[(ii)] For every $i$, the weights satisfy
\begin{equation*}
\frA_i=-\varepsilon_j\varepsilon_k\varepsilon_l
+\varepsilon_j\eta_{kl}^2+\varepsilon_k\eta_{jl}^2
+\varepsilon_l\eta_{jk}^2+2\eta_{jk}\eta_{jl}\eta_{kl}\leq0;
\end{equation*}
\item[(iii)] Its four vertex weights satisfy $\varepsilon\equiv 1$, and its six edge weights satisfy $\eta\equiv\tau_\sigma\in[0,1]$.
\end{enumerate}
Then the following conclusions hold.
\begin{enumerate}[label=\textup{(\alph*)}]
\item If $K_{ij}(f^*)(\varepsilon_i\varepsilon_j-\eta_{ij}^2)\ge0$ for every edge,
then $f\mapsto\calK^{(x)}(x(f))$ is a local diffeomorphism at $f^*$.
If also $\calK_i^{(x)}(x(f^*))\ge0$ at every vertex, then
$f\mapsto\calK^{(f)}(f)$ is a local diffeomorphism at $f^*$.

\item If $K_{ij}(f^*)\ge0$ and $\eta_{ij}\ge0$ for every edge, then
$f\mapsto\calK^{(f)}(f)$ is a local diffeomorphism at $f^*$.
\end{enumerate}
\end{theorem}
Theorem \ref{thm:scalar_rigidity} generalizes He--Xu--Zheng's results in \cite[Theorem 1.4]{HXZ}.
For Thurston's sphere packings, $\varepsilon\equiv1$, $\eta_{ij}=\cos\Phi_{ij}\in[0,1]$, and $x_i$ is the sphere radius.
Condition~\textup{(ii)} then amounts to requiring the three intersection angles on every face to have sum at least $\pi$; see Remark~\ref{Rmk: 1}. 
Thus at admissible metrics, part~\textup{(a)} includes the strict face-angle-sum case of
\cite[Theorem~1.4 and Corollary~3.10]{HXZ} and also permits equality.
Condition~\textup{(iii)} uses the constant-angle negative-definiteness result of \cite[Lemma~3.11]{HXZ}. 
We include it to give a common statement of the rigidity consequences, and the new definiteness argument concerns conditions~\textup{(i)} and~\textup{(ii)}.
Moreover, Condition~\textup{(ii)} is a test on the fixed weights for the metric condition~\textup{(i)}. 
Indeed, Lemma~\ref{lem:face_signs} gives nonnegative tetrahedron and face coefficients, and Remark~\ref{rem:generalized-well-centered} identifies their signs with the signs of the heights. 

The edge-curvature map is locally rigid without a curvature sign assumption.

\begin{theorem}\label{thm:Ricci}
Let the triangulation, weights, and metric $f^*$ satisfy the structure conditions and the tetrahedral conditions \textup{(i)}--\textup{(iii)} of Theorem~\ref{thm:scalar_rigidity}, with at least one of these conditions holding on each tetrahedron. 
For
\begin{equation*}
\mathbf K:\Omega\longrightarrow\mathbb R^E, \qquad \mathbf K(f)=(K_e(f))_{e\in E},
\end{equation*}
the derivative $D_f\mathbf K(f^*)$ is injective. 
Moreover, $\mathbf K$ is injective on a neighborhood of $f^*$.
\end{theorem}

Injectivity of the differential gives infinitesimal rigidity within the fixed conformal family. 
A nonsingular minor then gives injectivity on a neighborhood. 
For Thurston's sphere packings, compare the local uniqueness of the prescribed edge-deficit fiber in \cite[Theorem~4.2]{HXZ}.

The proofs of Theorem \ref{thm:scalar_rigidity} and Theorem \ref{thm:Ricci} share a core variational principle with the discrete Hilbert--Einstein functional as the action functional. 
The common angle term in the two rigidity proofs is the symmetric matrix $\Lambda_f=D_fJD_f^T$ of a single tetrahedron, with $D_f=(\frac{\partial\ell}{\partial f})$ and $J=(\frac{\partial\beta}{\partial\ell})$. 
For a positive diagonal matrix $W=\diag(c_i)$, set $C=-W\Lambda_fW$. 
This matrix satisfies the variational identity
\begin{equation}\label{eq:f32}
C_{ii}=-\sum_{j\in\sigma\setminus\{i\}}\cosh\ell_{ij}\, C_{ij}.
\end{equation}
Glickenstein \cite[Theorem 31]{Glickenstein JDG} derived an analogous identity for dihedral angle variations for three-dimensional Euclidean discrete conformal structures on Euclidean tetrahedra.
Equation \eqref{eq:f32} is its hyperbolic counterpart.
For the family \eqref{eq:length}, Theorem~\ref{thm:diagonal} further determines all off-diagonal entries of $C$.
Under assumption (i) or (ii) of Theorem \ref{thm:scalar_rigidity}, these off-diagonal entries are nonpositive, and each row contains at least one strictly negative entry.
Together with $\cosh\ell_{ij}>1$, the identity \eqref{eq:f32} then implies $C>0$, so $\Lambda_f<0$.
This sign property is the key local ingredient used in the proofs of Theorem \ref{thm:scalar_rigidity} and Theorem \ref{thm:Ricci}.
  
The next theorem obtains the identity \eqref{eq:f32} from a condition on the first derivatives at one parameter. It applies without a prescribed edge-length formula, real dual centers or signed heights.

\begin{theorem}\label{thm: new2}
Let $\sigma$ be a tetrahedron and let $f\mapsto\ell(f)$ be a $C^1$ family of nondegenerate compact hyperbolic tetrahedra on an open set in $\mathbb R^\sigma$. 
At a point $f^*$, suppose $\frac{\partial\ell_{ab}}{\partial f_s}=0$ for $s\notin\{a,b\}$ and suppose there are numbers $c_a>0$ such that, for every ordered pair $a\ne b$,
\[
\sinh\ell_{ab}\frac{\partial\ell_{ab}}{\partial f_a}
=\cosh\ell_{ab}-\frac{c_b}{c_a}.
\]
Then, at $f^*$, for each ordered pair $i\ne j$,
\begin{equation}\label{eq:intro-strong}
 \sum_{b\in\sigma} c_b\cosh\ell_{ib}\,
                 \frac{\partial\beta_{ij}}{\partial f_b}=0,
 \qquad \ell_{ii}=0 .
\end{equation}
Consequently, for each $i\in\sigma$,
\begin{equation}\label{eq:target2}
 c_i^2(\Lambda_f)_{ii}
    =-\sum_{j\ne i}\cosh\ell_{ij}\,c_ic_j(\Lambda_f)_{ij}.
\end{equation}
This gives \eqref{eq:f32}.
\end{theorem}

The constants $c_a$ in Theorem \ref{thm: new2} are fixed at the chosen parameter and may be chosen separately on each tetrahedron. 
Moreover, in the two-dimensional setting, we supplemented the Glickenstein--Thomas classification of discrete conformal structures in \cite{XZ MRL}.
This suggests that alternative formulas for discrete conformal structures may exist in 3-dimensional manifolds.
For example, assign $\cosh \ell_{ab}=\cosh(f_b-f_a)+\eta_{ab}e^{f_a+f_b}$ to the six edges of a tetrahedron. 
Wherever these data give admissible lengths, $\cosh \ell_{ab}-\frac{\partial \cosh \ell_{ab}}{\partial f_a}=e^{f_b-f_a}$, so Theorem~\ref{thm: new2} applies with $c_a=e^{f_a}$.
In this direction, Theorem \ref{thm: new2} confirms that \eqref{eq:target2} holds under the stated conditions for general discrete conformal structures on 3-dimensional manifolds.

\subsection{Organization}

Section \ref{sec:admissible} characterizes the admissible space of hyperbolic discrete conformal metrics via the principal minors of the scaled Gram matrix, and introduces the fundamental matrix decompositions.
Section \ref{sec:variation} derives first-order variation formulas for dihedral angles and establishes the diagonal identity for the Jacobian.
Section \ref{sec:thomas-comparison} identifies the real-center domain, interprets the algebraic coefficients geometrically, compares our formulas with Thomas's, and prove Theorem \ref{thm: new2} by a radial variation.
Section \ref{sec:definiteness} proves the negative definiteness of the Jacobian under the conditions of Theorem~\ref{thm:scalar_rigidity}.
Section \ref{sec:rigidity} computes the full Hilbert--Einstein Hessian in both coordinate systems, and proves the two rigidity theorems.

\medskip
\noindent\textbf{Acknowledgments.}
The research of Xu Xu is supported by the National Natural Science Foundation of China under Grant No.~12471057 and the Hubei Provincial Natural Science Fund for Outstanding Research Groups under Grant No.~2026AFA008. The research of Chao Zheng is supported by the China National Postdoctoral Program for Innovative Talents under Grant No.~BX20250068.

\medskip
\noindent\textbf{AI statement.}
In Section~\ref{sec:thomas-comparison}, AI tools assisted with algebraic derivations, symbolic simplification of dihedral-angle variation formulas and checks of the correspondence with Thomas's notation. The authors developed the core proof ideas, geometric constructions and final equivalence argument independently and manually verified the results of that section. 

\section{Admissible metrics and scaled Gram matrices}
\label{sec:admissible}

For a tetrahedron $\sigma=\{1,2,3,4\}$, let $\Omega_\sigma\subset\mathbb R^4$ consist of the parameters $f$ for which the six edge lengths in \eqref{eq:length} determine a nondegenerate compact hyperbolic tetrahedron.
Its edge-length Gram matrix is
\begin{equation*}
G=(\cosh \ell_{ij})_{i,j\in\sigma}=
\begin{pmatrix}
1&\cosh \ell_{12}&\cosh \ell_{13}&\cosh \ell_{14}\\
\cosh \ell_{12}&1&\cosh \ell_{23}&\cosh \ell_{24}\\
\cosh \ell_{13}&\cosh \ell_{23}&1&\cosh \ell_{34}\\
\cosh \ell_{14}&\cosh \ell_{24}&\cosh \ell_{34}&1
\end{pmatrix}.
\end{equation*}
Here and below $\ell_{ii}=0$.

\begin{proposition}[{\cite[Proposition~2.4.1]{TW}}]\label{Prop: non-degenerate condition}
A nondegenerate hyperbolic tetrahedron $\sigma=\{1,2,3,4\}$ with edge lengths $\ell_{12}, \ell_{13}, \ell_{14}, \ell_{23}, \ell_{24}, \ell_{34}$ exists if and only if all principal minors of $-G$ are negative.
\end{proposition}

The principal minors of orders one and two of $-G$ are $-1$ and $\det (-G_{\{i,j\}})=-\sinh^2\ell_{ij}<0$.
For a face with side lengths $a,b,c$ and $p=(a+b+c)/2$, 
\begin{equation*}
\begin{aligned}
\det G_{\rm face}
&=1+2\cosh a\cosh b\cosh c-\cosh^2a-\cosh^2b-\cosh^2c\\
&=4\sinh p\,\sinh(p-a)\sinh(p-b)\sinh(p-c).
\end{aligned}
\end{equation*}
For positive $a,b,c$, at most one of $p-a,p-b,p-c$ is nonpositive.
Thus $\det G_{\mathrm{face}}>0$ is equivalent to the strict triangle inequalities.
Thus Proposition~\ref{Prop: non-degenerate condition} reduces admissibility to $\det G_{\rm face}>0$ for each of the four faces and $\det G<0$.

To separate the fixed weights from the vertex parameters in $G$, set
\begin{equation}\label{eq:scg}
s_i=e^{f_i}>0,\quad c_i=\sqrt{1+\varepsilon_i s_i^2}>0,\quad
\kappa_i=\frac{c_i}{s_i}=\sqrt{\varepsilon_i+e^{-2f_i}}.
\end{equation}
The coordinate map $f\mapsto\kappa$ is a diffeomorphism from
$\mathbb R^V$ onto $\prod_i(\sqrt{\varepsilon_i},\infty)$, with inverse
$f_i=-\frac12\log(\kappa_i^2-\varepsilon_i)$.
In these coordinates, \eqref{eq:length} becomes
\begin{equation}\label{eq:f3}
\cosh \ell_{ij}=c_ic_j+\eta_{ij}s_is_j=s_is_j(\kappa_i\kappa_j+\eta_{ij}).
\end{equation}
The structure condition \eqref{eq:edgecondition} ensures that $\cosh \ell_{ij}>1$. 
Indeed, since $\varepsilon_i,\varepsilon_j\in\{0,1\}$, 
\begin{equation}\label{eq:f23}
\begin{aligned}
\cosh \ell_{ij}
&=\sqrt{1+\varepsilon_is_i^2+\varepsilon_js_j^2+\varepsilon_i\varepsilon_js_i^2s_j^2}+\eta_{ij}s_is_j\\
&\geq \sqrt{(1+\varepsilon_i\varepsilon_js_is_j)^2}+\eta_{ij}s_is_j\\
&=(\varepsilon_i\varepsilon_j+\eta_{ij})s_is_j+1>1.
\end{aligned}
\end{equation}

In the vertex order $(1,2,3,4)$, let $\kappa=(\kappa_1,\ldots,\kappa_4)^T$ and $S=\diag(s_1,s_2,s_3,s_4)$. Define
\begin{equation}\label{eq:f10}
P=\left(
   \begin{array}{cccc}
    -\varepsilon_1 & \eta_{12} & \eta_{13} & \eta_{14} \\
     \eta_{12} & -\varepsilon_2 & \eta_{23} & \eta_{24} \\
     \eta_{13} & \eta_{23} & -\varepsilon_3 & \eta_{34} \\
     \eta_{14} & \eta_{24} & \eta_{34} &-\varepsilon_4
    \end{array}
 \right),\quad
M = P + \kappa\kappa^T,\quad
q=-\det M.
\end{equation}
Equations \eqref{eq:scg}--\eqref{eq:f10} give
\begin{equation}\label{th-congruence-G}
M_{ii}=\kappa_i^2-\varepsilon_i=s_i^{-2},\qquad G=SMS.
\end{equation}
By Proposition \ref{Prop: non-degenerate condition}, on $\Omega_\sigma$,
\begin{equation}\label{eq:principal-minors}
\det M=\frac{\det G}{\prod_{a\in\sigma}s_a^2}<0,\qquad
Q_{\widehat k}:=\det M_{\widehat k}
=\frac{\det G_{\widehat k}}{\prod_{a\ne k}s_a^2}>0.
\end{equation}
Here a subscript $\widehat k=\sigma\setminus\{k\}$ means that the row and column indexed by $k$ are deleted, and the other indices retain their vertex labels.

For distinct $i,j,k,l$, define
\begin{equation}\label{eq:frA}
\frA_i:=(\adj P)_{ii}
=-\varepsilon_j\varepsilon_k\varepsilon_l
+\varepsilon_j\eta_{kl}^2+\varepsilon_k\eta_{jl}^2
+\varepsilon_l\eta_{jk}^2+2\eta_{jk}\eta_{jl}\eta_{kl},
\end{equation}
where $\adj$ denotes the adjugate. 
For any square matrix $A$ and vector $u$, it is well-known that
\begin{equation}\label{eq:rank-one-determinant}
\det(A+uu^T)=\det A+u^T\adj(A)u.
\end{equation}
With $A=P_{\widehat i}$ and $u=\kappa_{\widehat i}$, equations \eqref{eq:f10}, \eqref{eq:principal-minors} and \eqref{eq:rank-one-determinant} give 
\begin{equation*}
\begin{aligned}
Q_{\widehat i}
=&\det M_{\widehat i}
=\det P_{\widehat i}+\kappa^T_{\widehat i}\adj(P_{\widehat i})\kappa_{\widehat i}\\
=&\ \frA_i
 +(\varepsilon_k\varepsilon_l-\eta_{kl}^2)\kappa_j^2
 +(\varepsilon_j\varepsilon_l-\eta_{jl}^2)\kappa_k^2
 +(\varepsilon_j\varepsilon_k-\eta_{jk}^2)\kappa_l^2\\
&+2(\varepsilon_l\eta_{jk}+\eta_{jl}\eta_{kl})\kappa_j\kappa_k
 +2(\varepsilon_k\eta_{jl}+\eta_{jk}\eta_{kl})\kappa_j\kappa_l
+2(\varepsilon_j\eta_{kl}+\eta_{jk}\eta_{jl})\kappa_k\kappa_l.
\end{aligned}
\end{equation*}
In particular, $Q_{\widehat i}$ is independent of $\kappa_i$.
Let $\widetilde\Omega_\sigma$ be the image of $\Omega_\sigma$ in the $\kappa$-coordinates.
Then
\begin{equation*}
\widetilde\Omega_\sigma
=\left\{\kappa\in\prod_{i\in\sigma}(\sqrt{\varepsilon_i},\infty) \mid
Q_{\widehat i}>0\,\text{for}\, i\in \sigma,\ q>0\right\}.
\end{equation*}
These strict inequalities show that $\Omega_\sigma$ is open. 
The global admissible space $\Omega$ is also open, since it is the intersection of the inverse images of the finitely many sets $\Omega_\sigma$ under vertex restriction.

\section{Gram decomposition and dihedral-angle variations}
\label{sec:variation}

We prove the diagonal identity for the edge length \eqref{eq:length} in three steps. 
We differentiate an interior dihedral angle using $M^{-1}$, compute the off-diagonal entries of the Jacobian, and recover its diagonal from a single variation. 
The calculation follows the inverse Gram method of He--Xu--Zheng for Thurston's sphere packings \cite[Lemmas~3.1, 3.2, 3.5 and Theorem~3.6]{HXZ}. 
These identities also apply to admissible inversive distance sphere packings with $\varepsilon\equiv1$, as observed in \cite[Remark~3.7]{HXZ}. 
The decomposition $M=P+\kappa\kappa^T$ in \eqref{eq:f10} permits mixed vertex weights throughout this section. 
These calculations below require admissibility, but does not require the dual centers to lie in hyperbolic space.

\subsection{Vertex coordinates}
Define
\begin{equation}\label{eq:x}
x_i=\begin{cases}\arsinh(s_i),&\varepsilon_i=1,\\
s_i,&\varepsilon_i=0.\end{cases}
\end{equation}
For both vertex types, \eqref{eq:scg} and \eqref{eq:x} imply
\begin{equation}\label{eq:coordinate_derivatives}
\frac{dx_i}{df_i}=\frac{s_i}{c_i},\qquad
\frac{ds_i}{dx_i}=c_i,\qquad
\frac{dc_i}{dx_i}=\varepsilon_i s_i.
\end{equation}
Since $c_i^2-\varepsilon_i s_i^2=1$, differentiation gives
\begin{equation}\label{eq:f1}
\frac{d\kappa_i}{dx_i}
=\frac{\varepsilon_i s_i^2-c_i^2}{s_i^2}=-s_i^{-2},
\qquad
\frac{d\kappa_i}{df_i}=-\frac{1}{\kappa_i s_i^2}.
\end{equation}
When $\varepsilon\equiv1$, the coordinates $x_i=r_i$ are radii, with $s_i=\sinh r_i$ and $c_i=\cosh r_i$.
Taking $\eta_{ij}=\cos\Phi_{ij}$ in \eqref{eq:f3} gives Thurston's hyperbolic sphere packing length formula.

\subsection{First variation}

For an admissible tetrahedron, set
\begin{equation}\label{eq:Hh}
H=M^{-1},\quad h=H\kappa.
\end{equation}
The cofactor formula and \eqref{eq:principal-minors} give
\begin{equation}\label{eq:f36}
H_{ll}=\frac{\det M_{\widehat{l}}}{\det M}=-\frac{Q_{\widehat{l}}}{q}<0.
\end{equation}
By \eqref{th-congruence-G},
\begin{equation}\label{eq:E}
E_{ij}:=-\det M_{\{i,j\}}
=-\frac{\det G_{\{i,j\}}}{s_i^2s_j^2}
=\frac{\sinh^2\ell_{ij}}{s_i^2s_j^2}
>0.
\end{equation}
For each face opposite $l$, set
\begin{equation}\label{eq:face_inverse}
F^{(l)}=M_{\widehat l}^{-1},\qquad
b^{(l)}=F^{(l)}\kappa_{\widehat l}.
\end{equation}

\begin{lemma}\label{lem:schur}
For $u,v\ne l$,
\begin{equation}\label{eq:inverse-face-schur}
F_{uv}^{(l)}=H_{uv}-\frac{H_{ul}H_{lv}}{H_{ll}},
\end{equation}
and, for $k\ne l$,
\begin{equation}\label{eq:schur}
b_k^{(l)}=h_k-\frac{H_{kl}}{H_{ll}}h_l.
\end{equation}
\end{lemma}
\begin{proof}
The proof is the same as that of \cite[Lemma 3.1]{HXZ}, and we give a proof for completeness.
Order the vertices with $l$ last, and write
\begin{equation*}
M=\begin{pmatrix}
M_{\widehat l}&M_{\widehat l,l}\\
M_{l,\widehat l}&M_{ll}
\end{pmatrix}.
\end{equation*}
By \eqref{eq:face_inverse} and \eqref{eq:f10},
\begin{equation}\label{eq:face-tetra-schur}
M_{ll}-M_{l,\widehat l}F^{(l)} M_{\widehat l,l}
=\frac{\det M}{\det M_{\widehat l}}
=-\frac q{Q_{\widehat l}}<0.
\end{equation}
Then
\begin{equation}\label{eq:f18}
H
=\begin{pmatrix}
H_{\widehat l}&H_{\widehat l,l}\\
H_{l,\widehat l}&H_{ll}
\end{pmatrix}
=\begin{pmatrix}
F^{(l)}+F^{(l)} M_{\widehat l,l}H_{ll}M_{l,\widehat l}F^{(l)}
&-F^{(l)} M_{\widehat l,l}H_{ll}\\
-H_{ll}M_{l,\widehat l}F^{(l)}&(M_{ll}-M_{l,\widehat l}F^{(l)} M_{\widehat l,l})^{-1}
\end{pmatrix}.
\end{equation}
This implies $H_{\widehat l,l}=-F^{(l)} M_{\widehat l,l}H_{ll}$, and 
\begin{equation}\label{eq:f30}
\begin{aligned}
H_{\widehat l}
&=F^{(l)}+F^{(l)} M_{\widehat l,l}H_{ll}M_{l,\widehat l}F^{(l)}\\
&=F^{(l)}+(-H_{\widehat l,l}H_{ll}^{-1})H_{ll}(-H_{l,\widehat l}H_{ll}^{-1})\\
&=F^{(l)}+\frac{H_{\widehat l,l}H_{l,\widehat l}}{H_{ll}}.
\end{aligned}
\end{equation}
Taking the $(u,v)$-entry gives \eqref{eq:inverse-face-schur}. 
Since $h=H\kappa$ in \eqref{eq:Hh}, it follows that
\begin{equation}\label{eq:f33}
h_{\widehat l}=H_{\widehat l}\kappa_{\widehat l}+H_{\widehat l,l}\kappa_l,
\qquad
h_l=H_{l,\widehat l}\kappa_{\widehat l}+H_{ll}\kappa_l.
\end{equation}
Right-multiplying \eqref{eq:f30} by $\kappa_{\widehat l}$ yields
\begin{equation*}
b^{(l)}=F^{(l)}\kappa_{\widehat l}=\left(H_{\widehat l}-\frac{H_{\widehat l,l}H_{l,\widehat l}}{H_{ll}}\right)\kappa_{\widehat l}=h_{\widehat l}-\frac{H_{\widehat l,l}}{H_{ll}}h_l,
\end{equation*}
where the last equal sign uses \eqref{eq:f33}.
Taking the $k$-th component proves \eqref{eq:schur}.
\end{proof}

Let $R=\diag(s_1^2,s_2^2,s_3^2,s_4^2)$.
For $v\in\mathbb R^4$, consider the variation
\begin{equation}\label{eq:variation}
\delta x=Rv,\qquad \delta x_i=s_i^2v_i,\qquad \delta f_i=s_ic_iv_i,\qquad\delta\kappa=-v,
\end{equation}
where the last two identities follow from \eqref{eq:coordinate_derivatives} and \eqref{eq:f1}.

\begin{theorem}\label{thm:variation}
Let $\beta_{ij}\in(0,\pi)$ be the interior dihedral angle along edge $\{i,j\}$,
and let $\{k,l\}=\sigma\setminus\{i,j\}$.
For every admissible tetrahedron,
\begin{equation}\label{eq:beta_variation}
\delta\beta_{ij}
=-\sqrt{\frac q{E_{ij}}}
\left[b_l^{(k)}(Hv)_k+b_k^{(l)}(Hv)_l\right].
\end{equation}
In particular, for every $m\in\sigma$,
\begin{align}
\frac{\partial\beta_{ij}}{\partial f_m}
&=-\sqrt{\frac q{E_{ij}}}\frac1{s_mc_m}
\left(b_l^{(k)}H_{km}+b_k^{(l)}H_{lm}\right),\label{eq:beta_f}\\
\frac{\partial\beta_{ij}}{\partial x_m}
&=-\sqrt{\frac q{E_{ij}}}\frac1{s_m^2}
\left(b_l^{(k)}H_{km}+b_k^{(l)}H_{lm}\right).\label{eq:beta_x}
\end{align}
\end{theorem}
\begin{proof}
The proof of \eqref{eq:beta_variation} is the same as that of \cite[Lemma 3.2]{HXZ}, and we give a proof for completeness.
Set $y=Hv$. Since $P$ is fixed, equations \eqref{eq:f10} and \eqref{eq:variation} give
\begin{equation*}
\delta M=-v\kappa^T-\kappa v^T,
\qquad \delta H=-H(\delta M)H=yh^T+hy^T.
\end{equation*}
From \eqref{th-congruence-G}, $G^{-1}=S^{-1}HS^{-1}$.
The two faces meeting along $\{i,j\}$ are opposite $k$ and $l$. 
With our convention $G_{ab}=\cosh\ell_{ab}$, the cofactor formula for their interior angle \cite[Eq.~(3.4)]{MU} reads 
\begin{equation}\label{th-cos-beta}
\cos\beta_{ij}
=\frac{(G^{-1})_{kl}}{\sqrt{(G^{-1})_{kk}(G^{-1})_{ll}}}
=\frac{H_{kl}/(s_ks_l)}
 {\sqrt{(H_{kk}/s_k^2)(H_{ll}/s_l^2)}}
=\frac{H_{kl}}{\sqrt{H_{kk}H_{ll}}}.
\end{equation}
Differentiating \eqref{th-cos-beta} and using \eqref{eq:schur} gives
\begin{equation}\label{eq:f31}
-\sin\beta_{ij}\,\delta\beta_{ij}
=\frac{b_l^{(k)}y_k+b_k^{(l)}y_l}{\sqrt{H_{kk}H_{ll}}}.
\end{equation}
Since $0<\beta_{ij}<\pi$, \eqref{th-cos-beta} gives
\begin{equation}\label{Eq: sin beta}
\sin\beta_{ij}\sqrt{H_{kk}H_{ll}}
=\sqrt{1-\cos^2\beta_{ij}}\,\sqrt{H_{kk}H_{ll}}
=\sqrt{H_{kk}H_{ll}-H_{kl}^2}.
\end{equation}
Jacobi's complementary minor identity, together with \eqref{eq:f10} and \eqref{eq:E}, gives
\begin{equation}\label{th-jacobi}
H_{kk}H_{ll}-H_{kl}^2
=\det H_{\{k,l\}}
=\frac{\det M_{\{i,j\}}}{\det M}
=\frac{E_{ij}}{q}>0.
\end{equation}
Substituting \eqref{Eq: sin beta} and \eqref{th-jacobi} into \eqref{eq:f31} gives \eqref{eq:beta_variation}.
The choices $v=\frac{e_m}{s_mc_m}$ and $v=\frac{e_m}{s_m^2}$ in \eqref{eq:variation} give \eqref{eq:beta_f} and \eqref{eq:beta_x}, respectively.
\end{proof}

\begin{lemma}\label{lem:face-angle}
Let $\theta_i^{jl}$ be the angle at $i$ in the face $\{i,j,l\}$, and let $k$ be the opposite vertex.
Then
\begin{equation}\label{eq:thomas-face-angle-dictionary}
\sin\theta_i^{jl}=\frac{\sqrt{Q_{\widehat k}}}{s_i\sqrt{E_{ij}E_{il}}},\qquad
\cos\theta_i^{jl}=\frac{Q_{\widehat k}F_{jl}^{(k)}}{\sqrt{E_{ij}E_{il}}}.
\end{equation}
\end{lemma}
\begin{proof}
The hyperbolic cosine law gives
\begin{equation}\label{eq:face-cosine-cofactor}
\cos\theta_i^{jl}
=\frac{\cosh \ell_{ij}\cosh \ell_{il}-\cosh \ell_{jl}}
 {\sinh \ell_{ij}\sinh \ell_{il}}
=\frac{G_{ij}G_{il}-G_{jl}}{\sinh \ell_{ij}\sinh \ell_{il}}.
\end{equation}
By \eqref{th-congruence-G} and the cofactor formula,
\begin{equation}\label{eq:f6}
\begin{aligned}
G_{ij}G_{il}-G_{jl}
&=s_i^2s_js_l(M_{ij}M_{il}-M_{ii}M_{jl}),\\
M_{ij}M_{il}-M_{ii}M_{jl}
&=Q_{\widehat k}F_{jl}^{(k)}.
\end{aligned}
\end{equation}
Combining \eqref{eq:E}, \eqref{eq:face-cosine-cofactor} and \eqref{eq:f6} proves the cosine formula of (\ref{eq:thomas-face-angle-dictionary}).

For the sine part, direct calculation yields
\begin{align*}
\sin^2\theta_i^{jl}
&=1-\cos^2\theta_i^{jl}\\
&=\frac{1}{E_{ij}E_{il}}[E_{ij}E_{il}-(M_{ij}M_{il}-M_{ii}M_{jl})^2]\\
&=\frac{1}{E_{ij}E_{il}}\frac{1}{s_i^4s_j^2s_l^2}[(G_{ij}^2-1)(G_{il}^2-1)-(G_{ij}G_{il}-G_{jl})^2]\\
&=\frac{1}{E_{ij}E_{il}}\frac{1}{s_i^4s_j^2s_l^2}(1+2G_{ij}G_{il}G_{jl}-G_{ij}^2-G_{il}^2-G_{jl}^2)\\
&=\frac{1}{E_{ij}E_{il}}\frac{1}{s_i^4s_j^2s_l^2}\det G_{\widehat k}\\
&=\frac{1}{E_{ij}E_{il}}\frac{1}{s_i^2}Q_{\widehat k},
\end{align*}
where the third line uses (\ref{eq:E}) and (\ref{eq:f6}), and the last line uses (\ref{eq:principal-minors}).
Since $\theta_i^{jl}\in(0,\pi)$, taking the positive square root proves the sine formula of (\ref{eq:thomas-face-angle-dictionary}). 
\end{proof}

As a corollary of Theorem \ref{thm:variation} and Lemma \ref{lem:face-angle},
we can express an endpoint derivative through two derivatives at opposite vertices.

\begin{corollary}
For distinct $i,j,k,l$,
\begin{equation}\label{eq:thomas-endpoint-cosine}
\frac{\partial\beta_{il}}{\partial f_l}
=-\cos\theta_i^{jl}\frac{\partial\beta_{ij}}{\partial f_l}
 -\cos\theta_i^{kl}\frac{\partial\beta_{ik}}{\partial f_l}.
\end{equation}
\end{corollary}
\begin{proof}
Equations \eqref{eq:inverse-face-schur} and \eqref{eq:schur} give
\begin{equation*}
\begin{aligned}
b_l^{(k)}H_{kl}+b_k^{(l)}H_{ll}
&=\left(h_l-\frac{H_{lk}}{H_{kk}}h_k\right)H_{kl}
 +\left(h_k-\frac{H_{kl}}{H_{ll}}h_l\right)H_{ll}\\
&=h_k\left(H_{ll}-\frac{H_{lk}^2}{H_{kk}}\right)
=h_kF_{ll}^{(k)}.
\end{aligned}
\end{equation*}
By \eqref{eq:inverse-face-schur}, \eqref{eq:f36} and \eqref{th-jacobi},
\begin{equation}\label{eq:f35}
F_{ll}^{(k)}=\frac{H_{kk}H_{ll}-H_{kl}^2}{H_{kk}}
=-\frac{E_{ij}}{Q_{\widehat{k}}}.
\end{equation}
Substituting \eqref{eq:f35} into \eqref{eq:beta_f} gives
\begin{equation}\label{eq:thomas-nonendpoint-algebraic}
\frac{\partial\beta_{ij}}{\partial f_l}
=\frac{h_k\sqrt{qE_{ij}}}{s_lc_lQ_{\widehat k}}.
\end{equation}
Using \eqref{eq:thomas-face-angle-dictionary}, this yields
\begin{equation*}
\begin{aligned}
\cos\theta_i^{jl}\frac{\partial\beta_{ij}}{\partial f_l}
 +\cos\theta_i^{kl}\frac{\partial\beta_{ik}}{\partial f_l}
&=\frac{Q_{\widehat k}F_{jl}^{(k)}}{\sqrt{E_{ij}E_{il}}}\frac{h_k\sqrt{qE_{ij}}}{s_lc_lQ_{\widehat{k}}}
+\frac{Q_{\widehat j}F_{kl}^{(j)}}{\sqrt{E_{ik}E_{il}}}\frac{h_j\sqrt{qE_{ik}}}{s_lc_lQ_{\widehat{j}}}\\
&=\frac{\sqrt q}{s_lc_l\sqrt{E_{il}}}
       \left(h_kF_{jl}^{(k)}+h_jF_{kl}^{(j)}\right)\\
&=\frac{\sqrt q}{s_lc_l\sqrt{E_{il}}}
\left[h_k\left(H_{jl}-\frac{H_{jk}H_{kl}}{H_{kk}}\right)
     +h_j\left(H_{kl}-\frac{H_{kj}H_{jl}}{H_{jj}}\right)\right]\\
&=\frac{\sqrt q}{s_lc_l\sqrt{E_{il}}}
       \left(b_k^{(j)}H_{jl}+b_j^{(k)}H_{kl}\right)\\
&=-\frac{\partial\beta_{il}}{\partial f_l},
\end{aligned}
\end{equation*}
where the last three equalities use \eqref{eq:inverse-face-schur}, \eqref{eq:schur} and \eqref{eq:beta_f}, respectively.
\end{proof}

\begin{remark}
Equation~\eqref{eq:thomas-endpoint-cosine} also appears in \cite[Proposition~31, p.~88]{Thomas}.
The algebraic proof above applies throughout the admissible space, including parameters for which some dual center vectors are not timelike.
\end{remark}

\subsection{The Jacobian and its diagonal}

Write $\ell=(\ell_e)_{e\in E(\sigma)}$ and $\beta=(\beta_e)_{e\in E(\sigma)}$ in the same edge order. The differential of the map $x\mapsto\ell(x)$ restricts the six edge variables to the four vertex variations.
Set
\begin{equation}\label{eq:aij}
a_{ij}=s_i^2(\varepsilon_i\kappa_j+\eta_{ij}\kappa_i),
\end{equation}
and define the $4\times6$ length Jacobian $D$ by
\begin{equation}\label{eq:f2}
D_{i,e}=\frac{\partial \ell_e}{\partial x_i},\qquad
\delta\ell=D^T\delta x=D^TRv,
\end{equation}
where \eqref{eq:variation} is used.
Differentiating \eqref{eq:f3} and using \eqref{eq:coordinate_derivatives} and \eqref{eq:aij} gives
\begin{equation*}
\sinh \ell_{ij}\frac{\partial \ell_{ij}}{\partial x_i}
=\varepsilon_i s_ic_j+\eta_{ij}c_is_j
=s_is_j(\varepsilon_i\kappa_j+\eta_{ij}\kappa_i)
=a_{ij}\frac{s_j}{s_i}.
\end{equation*}
Thus the only possibly nonzero entries in column $ij$ are
\begin{equation}\label{eq:D-entries}
D_{i,ij}=\frac{\partial \ell_{ij}}{\partial x_i}=\frac{a_{ij}}{s_i^2\sqrt{E_{ij}}},\qquad
D_{j,ij}=\frac{a_{ji}}{s_j^2\sqrt{E_{ij}}},
\end{equation}
where \eqref{eq:E} is used.
Let $J=(\frac{\partial\beta_e}{\partial \ell_{e'}})_{e,e'\in E(\sigma)}$.
By the Schl\"afli formula 
\begin{equation}\label{eq:schlafli}
d\Vol(\sigma)=-\frac12\sum_{e\in E(\sigma)}\ell_e\,d\beta_e,
\end{equation}
we have
\begin{equation*}
\begin{aligned}
0=d^2\Vol
&=-\frac12\sum_e d\ell_e\wedge d\beta_e\\
&=-\frac12\sum_{e,e'}J_{e,e'}\,d\ell_e\wedge d\ell_{e'}\\
&=-\frac12\sum_{e<e'}(J_{e,e'}-J_{e',e})\,d\ell_e\wedge d\ell_{e'}.
\end{aligned}
\end{equation*}
By the Gram criterion, the admissible six-tuples of edge lengths form an open subset of $\R^6$. 
Hence the forms $d\ell_e\wedge d\ell_{e'}$ for $e<e'$ are linearly independent, so $J=J^T$. The chain rule gives
\begin{equation}\label{eq:beta-chain-rule}
\delta\beta=J\delta\ell=JD^TRv.
\end{equation}
where (\ref{eq:f2}) is used.
Define
\begin{equation}\label{eq:compressed}
\Lambda_x=DJD^T,\qquad B=-R\Lambda_xR.
\end{equation}

\begin{lemma}\label{lem:Boff}
For complementary pairs $\{i,j\}$ and $\{k,l\}$,
\begin{equation}\label{eq:Boff}
B_{ij}=-\frac{\sqrt q}{E_{ij}}
\left(h_kb_l^{(k)}+h_lb_k^{(l)}\right).
\end{equation}
\end{lemma}
\begin{proof}
Equations \eqref{eq:D-entries}, \eqref{eq:beta-chain-rule} and \eqref{eq:compressed} give
\begin{equation}\label{eq:Bv-first}
(Bv)_i=-(RD\delta\beta)_i
=-\sum_{j\ne i}\frac{a_{ij}}{\sqrt{E_{ij}}}\delta\beta_{ij}.
\end{equation}
Substituting \eqref{eq:beta_variation} into \eqref{eq:Bv-first} and extracting the coefficient of $v_j$ yields
\begin{equation*}
\frac{B_{ij}}{\sqrt q}
=\frac{a_{ij}}{E_{ij}}
 (b_l^{(k)}H_{kj}+b_k^{(l)}H_{lj})
+\frac{a_{ik}}{E_{ik}}
 (b_l^{(j)}H_{jj}+b_j^{(l)}H_{lj})
 +\frac{a_{il}}{E_{il}}
 (b_k^{(j)}H_{jj}+b_j^{(k)}H_{kj}).
\end{equation*}
Expanding each bracket by \eqref{eq:inverse-face-schur} and \eqref{eq:schur} gives
\begin{equation*}
\begin{aligned}
b_l^{(k)}H_{kj}+b_k^{(l)}H_{lj}
&=h_k\left(H_{lj}-\frac{H_{lk}H_{kj}}{H_{kk}}\right)
 +h_l\left(H_{kj}-\frac{H_{kl}H_{lj}}{H_{ll}}\right)\\
&=h_kF_{lj}^{(k)}+h_lF_{kj}^{(l)},\\
b_l^{(j)}H_{jj}+b_j^{(l)}H_{lj}
&=h_l\left(H_{jj}-\frac{H_{jl}^2}{H_{ll}}\right)
=h_lF_{jj}^{(l)},\\
b_k^{(j)}H_{jj}+b_j^{(k)}H_{kj}
&=h_k\left(H_{jj}-\frac{H_{jk}^2}{H_{kk}}\right)
=h_kF_{jj}^{(k)}.
\end{aligned}
\end{equation*}
Then
\begin{equation*}
\frac{B_{ij}}{\sqrt q}
=h_k\left(\frac{a_{ij}}{E_{ij}}F_{lj}^{(k)}+\frac{a_{il}}{E_{il}}F_{jj}^{(k)}\right)
+h_l\left(\frac{a_{ij}}{E_{ij}}F_{kj}^{(l)}+\frac{a_{ik}}{E_{ik}}F_{jj}^{(l)}\right).
\end{equation*}
To identify the coefficient of $h_k$, it suffices to show that
\begin{equation}\label{th-three-identity}
\frac{a_{ij}}{E_{ij}}F^{(k)}_{lj}
+\frac{a_{il}}{E_{il}}F^{(k)}_{jj}
=-\frac{b_l^{(k)}}{E_{ij}}.
\end{equation}
The coefficient of $h_l$ then follows by interchanging $k$ and $l$.
Since $M_{ii}=s_i^{-2}$ in (\ref{th-congruence-G}), $M_{ij}=\kappa_i\kappa_j+\eta_{ij}$ in (\ref{eq:f10}), and $\kappa_i^2-s_i^{-2}=\varepsilon_i$, 
we can rewrite $a_{ij}$ in \eqref{eq:aij} as
\begin{equation}\label{eq:a-matrix}
a_{ij}=\frac{\kappa_iM_{ij}}{M_{ii}}-\kappa_j,\qquad
a_{il}=\frac{\kappa_iM_{il}}{M_{ii}}-\kappa_l.
\end{equation}
The $(i,l)$-entry of $M_{\widehat{k}}F^{(k)}=\mathrm{Id}$ in \eqref{eq:face_inverse} is 
\begin{equation*}
M_{ii}F_{il}^{(k)}+M_{ij}F_{jl}^{(k)}+M_{il}F_{ll}^{(k)}=0.
\end{equation*}
Multiplying it by $\frac{\kappa_i}{M_{ii}}$ and using (\ref{eq:face_inverse}) and \eqref{eq:a-matrix} gives
\begin{equation*}
b_l^{(k)}
=\kappa_iF_{il}^{(k)}+\kappa_jF_{jl}^{(k)}+\kappa_lF_{ll}^{(k)}
=-a_{ij}F_{jl}^{(k)}-a_{il}F_{ll}^{(k)}.
\end{equation*}
Since $-\frac{1}{Q_{\widehat{k}}}=\frac{F_{ll}^{(k)}}{E_{ij}}=\frac{F_{jj}^{(k)}}{E_{il}}$ by \eqref{eq:f35}, it follows that
\begin{equation*}
\frac{a_{ij}}{E_{ij}}F_{lj}^{(k)}+\frac{a_{il}}{E_{il}}F_{jj}^{(k)}
=\frac{a_{ij}F_{lj}^{(k)}+a_{il}F_{ll}^{(k)}}{E_{ij}}
=-\frac{b_l^{(k)}}{E_{ij}}.
\end{equation*}
This proves \eqref{th-three-identity}.
\end{proof}

Let $D_f$ be the $4\times6$ Jacobian defined by $d\ell=D_f^Tdf$.
Equation~\eqref{eq:coordinate_derivatives} gives
\begin{equation*}
D_f=UD,\qquad U=\diag\left(\frac{1}{\kappa_i}\right).
\end{equation*}
The corresponding restricted matrix is
\begin{equation}\label{eq:f5}
\Lambda_f=D_fJD_f^T=U\Lambda_xU.
\end{equation}
Define
\begin{equation}\label{eq:C}
C=S^{-1}BS^{-1}=-S\Lambda_xS=-W\Lambda_fW,
\qquad W=\diag(c_i).
\end{equation}
Since $S$ and $W$ are positive diagonal matrices, the congruences in \eqref{eq:C} show the positive definiteness of $C$ is equivalent to the negative definiteness of either $\Lambda_x$ or $\Lambda_f$.

Lemma~\ref{lem:Boff} determines the six off-diagonal entries of $C$. The next theorem recovers the diagonal for the family \eqref{eq:length}. Its diagonal relation also follows from Theorem~\ref{thm: new2}, while its off-diagonal formula supplies the signs needed in Section~\ref{sec:definiteness}.

\begin{theorem}\label{thm:diagonal}
For every $f\in\Omega_\sigma$ and every $i\in\sigma$, 
\begin{align}
C_{ii}&=-\sum_{j\ne i}\cosh \ell_{ij}\,C_{ij},\label{eq:Cdiag}\\
C_{ij}&=-\frac{\sqrt q}{s_is_jE_{ij}}
\left(h_kb_l^{(k)}+h_lb_k^{(l)}\right)\quad(i\ne j),\label{eq:Coff}
\end{align}
where $\{k,l\}=\sigma\setminus\{i,j\}$. Equivalently,
\begin{equation}\label{eq:Lambda_f_identity}
c_i^2(\Lambda_f)_{ii}
=-\sum_{j\ne i}\cosh \ell_{ij}\,c_ic_j(\Lambda_f)_{ij}.
\end{equation}
\end{theorem}
\begin{proof}
Take $v=\kappa$ in \eqref{eq:variation}.
Since $H\kappa=h$ in \eqref{eq:Hh}, equations \eqref{eq:beta_variation} and \eqref{eq:Boff} give
\begin{equation*}
\delta\beta_{ij}
=-\sqrt{\frac{q}{E_{ij}}}\left(b_l^{(k)}h_k+b_k^{(l)}h_l\right)
=\sqrt{E_{ij}}B_{ij}.
\end{equation*}
Substitution in \eqref{eq:Bv-first} yields
\begin{equation*}
(B\kappa)_i=-\sum_{j\ne i}a_{ij}B_{ij}.
\end{equation*}
Then
\begin{equation*}
B_{ii}\kappa_i+\sum_{j\ne i}\kappa_jB_{ij}=-\sum_{j\ne i}a_{ij}B_{ij}.
\end{equation*}
Using \eqref{eq:a-matrix} and $M_{ii}=s_i^{-2}$ in (\ref{th-congruence-G}), we obtain
\begin{equation}\label{th-B-diagonal}
B_{ii}
=-\sum_{j\ne i}\frac{a_{ij}+\kappa_j}{\kappa_i}B_{ij}
=-s_i^2\sum_{j\ne i}M_{ij}B_{ij}.
\end{equation}
Finally, equations \eqref{eq:C}, \eqref{th-B-diagonal} and \eqref{th-congruence-G} give
\begin{equation*}
C_{ii}=\frac{B_{ii}}{s_i^2}
=-\sum_{j\ne i}M_{ij}s_is_jC_{ij}
=-\sum_{j\ne i}\cosh \ell_{ij}\,C_{ij}.
\end{equation*}
Equation~\eqref{eq:Coff} follows from \eqref{eq:Boff} and $C_{ij}=\frac{B_{ij}}{s_is_j}$, while \eqref{eq:Lambda_f_identity} follows from $C=-W\Lambda_fW$ in \eqref{eq:C}.
\end{proof}

\begin{remark}
Glickenstein \cite[Theorem 31]{Glickenstein JDG} established a useful identity for the variations of dihedral angles in a Euclidean tetrahedron induced by 3-dimensional Euclidean discrete conformal structures. 
Equation \eqref{eq:Cdiag} is the corresponding hyperbolic analogue for the length formula \eqref{eq:length}.
In Subsection \ref{Subsec: new}, we derive \eqref{eq:Cdiag} first from Thomas's formulas on the real-center domain, and then from radial motion under the pointwise hypotheses of Theorem~\ref{thm: new2}, which requires neither real centers nor signed heights.
\end{remark}

\section{Centers, signed heights, and Thomas's formulas}
\label{sec:thomas-comparison}

The formulas of Section \ref{sec:variation} hold on the admissible space.
When the face and tetrahedron centers lie in hyperbolic space,
the coefficients $h_l$ and $b_k^{(l)}$ determine the signed distances between consecutive centers.
This is the domain considered by Thomas in his axiomatic assumptions \cite[Section~6.1, pp.~74--75]{Thomas}, where he establishes his three-dimensional height formulas \cite[Proposition~29, pp.~81--84]{Thomas}.
We identify this domain and recover the height formulas via Gram matrix computations.
The final subsection proves Theorem \ref{thm: new2}.

\subsection{Center vectors}\label{subsec:minor-heights}

We first construct a representative for each dual center that is defined at every admissible metric. 
Work in the hyperboloid model in $\mathbb R^{3,1}$, with bilinear form $\langle\,\cdot\,,\,\cdot\,\rangle$ of signature $(3,1)$.
Represent the vertices of the tetrahedron by future-pointing unit timelike vectors $p_a$, so that $\langle p_a,p_b\rangle=-G_{ab}$.
Define
\begin{equation*}
w_a=\frac{p_a}{s_a}.
\end{equation*}
Equation \eqref{th-congruence-G} gives $\langle w_a,w_b\rangle=-M_{ab}$.
For every nonempty $\tau\subseteq\sigma$, write $M_\tau$ for the principal submatrix on its vertices and $\kappa_\tau$ for the corresponding subvector. 
Admissibility gives $\det M_\tau\ne0$, so we may set
\begin{equation}\label{eq:thomas-tI}
y^\tau=M_\tau^{-1}\kappa_\tau,\qquad
Y_\tau=\sum_{a\in\tau}y_a^\tau w_a,\qquad
t_\tau=\kappa_\tau^TM_\tau^{-1}\kappa_\tau.
\end{equation}
For $b\in\tau$, we have
\begin{equation}\label{eq:thomas-center-innerproducts}
\langle Y_\tau,p_b\rangle
=-s_b\sum_{a\in\tau}M_{ba}y_a^\tau
=-s_b\kappa_b=-c_b<0,
\end{equation}
and
\begin{equation}\label{eq:thomas-center-innerproducts2}
\langle Y_\tau,Y_\tau\rangle
=-(y^\tau)^TM_\tau y^\tau
=-\kappa_\tau^TM_\tau^{-1}\kappa_\tau=-t_\tau.
\end{equation}
Thus $Y_\tau$ is timelike if and only if $t_\tau>0$.
In that case, \eqref{eq:thomas-center-innerproducts} fixes its future orientation, and its unit normalization is
\begin{equation}\label{eq:f16}
z_\tau=\frac{Y_\tau}{\sqrt{t_\tau}}.
\end{equation}
For $\tau\subseteq\rho$ and $b\in\tau$, \eqref{eq:thomas-center-innerproducts} also yields
\begin{equation*}
\langle Y_\rho-Y_\tau,p_b\rangle=0.
\end{equation*}
For a singleton, \eqref{eq:thomas-tI} reduces to $Y_{\{i\}}=c_ip_i$, $t_{\{i\}}=c_i^2$, and $z_{\{i\}}=p_i$.
We shall verify below that the normalized vectors \eqref{eq:f16} are the dual centers.

\subsection{Partial edge lengths}

Write $t_{ij}=t_{\{i,j\}}$ and set $N_{ij}:=\frac{a_{ij}}{s^2_i}=\varepsilon_i\kappa_j+\eta_{ij}\kappa_i$.
For $A=M_{\{i,j\}}$, equations \eqref{eq:E} and \eqref{eq:f10} give 
\begin{equation}\label{eq:edge-inverse-expanded}
A^{-1}
=\frac1{E_{ij}}
\begin{pmatrix}
-M_{jj}&M_{ij}\\
M_{ij}&-M_{ii}
\end{pmatrix}
=\frac1{E_{ij}}
\begin{pmatrix}
-(\kappa_j^2-\varepsilon_j)&\kappa_i\kappa_j+\eta_{ij}\\
\kappa_i\kappa_j+\eta_{ij}&-(\kappa_i^2-\varepsilon_i)
\end{pmatrix}.
\end{equation}
Thus
\begin{equation}\label{eq:f7}
A^{-1}\kappa_{\{i,j\}}
=\frac1{E_{ij}}
\binom{\varepsilon_j\kappa_i+\eta_{ij}\kappa_j}
      {\varepsilon_i\kappa_j+\eta_{ij}\kappa_i}
=\frac1{E_{ij}}\binom{N_{ji}}{N_{ij}}.
\end{equation}
Combining with \eqref{eq:thomas-tI} yields
\begin{equation}\label{eq:f25}
\begin{aligned}
t_{ij}
&=\frac{\kappa_iN_{ji}+\kappa_jN_{ij}}{E_{ij}}\\
&=\frac{\varepsilon_j\kappa_i^2+\varepsilon_i\kappa_j^2
       +2\eta_{ij}\kappa_i\kappa_j}{E_{ij}}\\
&=\frac{(\varepsilon_j\kappa_i-\varepsilon_i\kappa_j)^2
 +2(\varepsilon_i\varepsilon_j+\eta_{ij})\kappa_i\kappa_j}{E_{ij}}>0,
\end{aligned}
\end{equation}
where the strict inequality follows from \eqref{eq:edgecondition}.
In particular, every edge center vector is timelike.

The unit tangent at $p_i$ toward $p_j$ is
\begin{equation}\label{eq:f8}
e_{ij}=\frac{p_j-\cosh \ell_{ij}\,p_i}{\sinh \ell_{ij}},\qquad
\langle e_{ij},p_i\rangle=0,\qquad
\langle e_{ij},e_{ij}\rangle=1.
\end{equation}
By (\ref{eq:thomas-tI}) and (\ref{eq:f7}), we have
\begin{equation*}
\begin{aligned}
Y_{\{i,j\}}&=\frac{N_{ji}}{E_{ij}}\frac{p_i}{s_i}+\frac{N_{ij}}{E_{ij}}\frac{p_j}{s_j}\\
&=\left(\frac{N_{ji}}{E_{ij}s_i}+\frac{N_{ij}\cosh \ell_{ij}}{E_{ij}s_j}\right)p_i+\frac{N_{ij}\sinh \ell_{ij}}{E_{ij}s_j}e_{ij}\\
&=\left(\frac{N_{ji}}{E_{ij}s_i}+\frac{N_{ij}\cosh \ell_{ij}}{E_{ij}s_j}\right)p_i+\frac{s_iN_{ij}}{\sqrt{E_{ij}}}e_{ij}.
\end{aligned}
\end{equation*}
where the second line uses (\ref{eq:f8}), and the last line uses (\ref{eq:E}).
Since $-\langle Y_{\{i,j\}},p_i\rangle=c_i$ by \eqref{eq:thomas-center-innerproducts},
it follows that
\begin{equation}\label{eq:edge-center-decomposition}
 Y_{\{i,j\}}=c_i p_i+\frac{s_iN_{ij}}{\sqrt{E_{ij}}}e_{ij}.
\end{equation}
One can calculate it directly.
Since $t_{ij}>0$ by \eqref{eq:f25},
there is a unique $d_{ij}\in\mathbb R$ such that
\begin{equation*}
z_{\{i,j\}}=(\cosh d_{ij})\,p_i+(\sinh d_{ij})\,e_{ij}.
\end{equation*}
By (\ref{eq:f16}) and \eqref{eq:edge-center-decomposition},
\begin{equation*}
z_{\{i,j\}}=\frac{Y_{\{i,j\}}}{\sqrt{t_{ij}}}
=\frac{c_i}{\sqrt{t_{ij}}} p_i+\frac{s_iN_{ij}}{\sqrt{E_{ij}t_{ij}}}e_{ij}.
\end{equation*}
Thus
\begin{equation}\label{eq:thomas-edge-dictionary}
\cosh d_{ij}=\frac{c_i}{\sqrt{t_{ij}}},\qquad
\sinh d_{ij}=\frac{s_iN_{ij}}{\sqrt{E_{ij}t_{ij}}},\qquad
\tanh d_{ij}=\frac{N_{ij}}{\kappa_i\sqrt{E_{ij}}}.
\end{equation}
On the other hand, differentiation of \eqref{eq:f3} gives
\begin{equation*}
\sinh \ell_{ij}\frac{\partial \ell_{ij}}{\partial f_i}
=\frac{\varepsilon_i s_i^2c_j}{c_i}+\eta_{ij}s_is_j
=\frac{s_is_jN_{ij}}{\kappa_i}.
\end{equation*}
Thus, by \eqref{eq:E} and \eqref{eq:thomas-edge-dictionary},
\begin{equation}\label{eq:f20}
\frac{\partial \ell_{ij}}{\partial f_i}
=\frac{N_{ij}}{\kappa_i\sqrt{E_{ij}}}
=\tanh d_{ij}.
\end{equation}
This is the hyperbolic variation relation in \cite[Definition~15, equation~(4.1.2), p.~40]{Thomas}.
Since
\begin{equation*}
p_j=(\cosh \ell_{ij})\,p_i+(\sinh \ell_{ij})\,e_{ij},\qquad
e_{ji}=-(\sinh \ell_{ij})\,p_i-(\cosh \ell_{ij})\,e_{ij},
\end{equation*}
we obtain
\begin{equation}\label{eq:directed-addition}
-\langle z_{\{i,j\}},p_j\rangle =\cosh(\ell_{ij}-d_{ij}),\qquad
\langle z_{\{i,j\}},e_{ji}\rangle =\sinh(\ell_{ij}-d_{ij}).
\end{equation}
The definition at vertex $j$ now gives $d_{ji}=\ell_{ij}-d_{ij}$.
The signed addition rule holds when the edge center lies outside the edge segment.
Moreover, \eqref{eq:thomas-edge-dictionary} gives
\begin{equation}\label{eq:f34}
\frac{\cosh d_{ij}}{\cosh d_{ji}}=\frac{c_i}{c_j}.
\end{equation}
Multiplying this identity around a face yields
\begin{equation*}
\cosh d_{ij}\cosh d_{jk}\cosh d_{ki}=\cosh d_{ji}\cosh d_{kj}\cosh d_{ik},
\end{equation*}
which is the compatibility condition of \cite[Definition~14, p.~39]{Thomas}.
Since $d_{ij}$ depends only on $f_i$ and $f_j$, the resulting partial edge lengths satisfy the remaining locality requirement in \cite[Definition~15, p.~40]{Thomas}.

To identify the centers of faces and tetrahedra, consider the unit tangent
\begin{equation}\label{eq:f27}
T_{ij}=(\sinh d_{ij})\,p_i+(\cosh d_{ij})\,e_{ij}
\end{equation}
at $z_{\{i,j\}}$ along the oriented edge.
Equations~\eqref{eq:thomas-edge-dictionary} and \eqref{eq:directed-addition} show that
\begin{equation}\label{eq:f26}
\begin{aligned}
\cosh \ell_{ij}-\sinh \ell_{ij}\tanh d_{ij}
&=\frac{\cosh \ell_{ij}\cosh d_{ij}-\sinh \ell_{ij}\sinh d_{ij}}{\cosh d_{ij}}\\
&=\frac{\cosh(\ell_{ij}-d_{ij})}{\cosh d_{ij}}
=\frac{\cosh d_{ji}}{\cosh d_{ij}}=\frac{c_j}{c_i}.
\end{aligned}
\end{equation}
Substituting \eqref{eq:f8} and \eqref{eq:f26} into \eqref{eq:f27} gives
\begin{equation*}
\begin{aligned}
T_{ij}
&= (\sinh d_{ij})p_i+
 \frac{\cosh d_{ij}}{\sinh\ell_{ij}}(p_j-\cosh\ell_{ij}\,p_i)
=\frac{\cosh d_{ij}}{\sinh\ell_{ij}}
  \left(p_j-\frac{c_j}{c_i}p_i\right).
\end{aligned}
\end{equation*}
Hence
\begin{equation}\label{eq:f24}
\langle z,T_{ij}\rangle=0\quad\Longleftrightarrow\quad
\frac{\langle z,p_i\rangle}{c_i}=\frac{\langle z,p_j\rangle}{c_j}.
\end{equation}
Equation~\eqref{eq:f24} specifies the hyperplane perpendicular to the edge at its center.
For $z\in\operatorname{span}\{p_a\mid a\in\tau\}$,
the corresponding equations for all edges of $\tau$ say that $\frac{\langle z,p_a\rangle}{c_a}$ is independent of $a\in\tau$.
By the invertibility of $M_\tau$ and \eqref{eq:thomas-center-innerproducts}, their solution space is the line spanned by $Y_\tau$.
This line has a future-pointing unit representative precisely when $t_\tau>0$, in which case that representative is $z_\tau$ in \eqref{eq:f16}.
Thus the vectors $Y_\tau$ represent the subsimplex centers in the extended projective model, and $z_\tau$ is their hyperbolic realization whenever it exists.
We call
\begin{equation}\label{eq:thomas-center-domain}
\Omega_{\rm cen}^\sigma
=\{f\in\Omega_\sigma \mid t_\tau>0 \text{ for every nonempty }\tau\subseteq\sigma\}
\end{equation}
the \emph{real-center domain}.
Note that $\Omega_{\rm cen}^\sigma$ is defined for the edge length formula \eqref{eq:length}.
For some choices of weights, $\Omega_{\rm cen}^\sigma$ is a proper subset of $\Omega_\sigma$, as Example~\ref{Ex: 1} shows.

\subsection{Signed heights and the real-center domain}\label{subsec:signed-heights}

The signed heights can be read from orthogonal projections along a flag $\{i,j\}\subset\{i,j,k\}\subset\sigma$. 
Order the vertices as $i,j,k,l$ in the following block matrices.
For $\widehat l=\{i,j,k\}$, write $t_{ijk}=t_{\widehat l}$ and
\begin{equation*}
M_{\widehat l}=\begin{pmatrix}A&r\\r^T&M_{kk}\end{pmatrix},
\qquad A=M_{\{i,j\}},\qquad r=(M_{ik},M_{jk})^T.
\end{equation*}
By \eqref{eq:edge-inverse-expanded}, the Schur complement of $A$ is
\begin{equation}\label{eq:f12}
\begin{aligned}
\zeta&=M_{kk}-r^TA^{-1}r\\
&=\frac{M_{kk}E_{ij}+M_{jj}M_{ik}^2
             -2M_{ij}M_{ik}M_{jk}+M_{ii}M_{jk}^2}{E_{ij}}\\
&=\frac{\det M_{\widehat l}}{\det A}
=-\frac{Q_{\widehat l}}{E_{ij}}<0.
\end{aligned}
\end{equation}
Block inversion gives
\begin{equation*}
M_{\widehat l}^{-1}
=\begin{pmatrix}
A^{-1}+A^{-1}r\zeta^{-1}r^TA^{-1}&-A^{-1}r\zeta^{-1}\\
-\zeta^{-1}r^TA^{-1}&\zeta^{-1}
\end{pmatrix}.
\end{equation*}
Left-multiplying this matrix by $\kappa_{\widehat l}$ and using \eqref {eq:face_inverse}, we obtain
\begin{equation}\label{eq:edge-face-coefficient-relation}
b_k^{(l)}=(M_{\widehat l}^{-1} \kappa_{\widehat l})_k=\zeta^{-1}(\kappa_k-r^TA^{-1}\kappa_{\{i,j\}}),
\end{equation}
and
\begin{equation}\label{eq:f13}
\begin{aligned}
\binom{b_i^{(l)}}{b_j^{(l)}}
&=(A^{-1}+A^{-1}r\zeta^{-1}r^TA^{-1})\kappa_{\{i,j\}}-A^{-1}r\zeta^{-1}\kappa_k\\
&=A^{-1}\kappa_{\{i,j\}}-A^{-1}r\,b_k^{(l)},
\end{aligned}
\end{equation}
where the last line uses (\ref{eq:edge-face-coefficient-relation}).
Equations (\ref{eq:thomas-tI}), \eqref{eq:edge-face-coefficient-relation} and (\ref{eq:f13}) give
\begin{equation}\label{Eq:f14}
\begin{aligned}
Y_{\widehat{l}}
&= b_i^{(l)} w_i + b_j^{(l)} w_j + b_k^{(l)} w_k \\
&= \big(A^{-1}\kappa_{\{i,j\}}\big)_i w_i + \big(A^{-1}\kappa_{\{i,j\}}\big)_j w_j
+ b_k^{(l)}\left(w_k - \sum_{a\in\{i,j\}}(A^{-1}r)_a w_a\right) \\
&= Y_{\{i,j\}} + b_k^{(l)} u_{ij,k},
\end{aligned}
\end{equation}
where
\begin{equation*}
u_{ij,k}=w_k-\sum_{a\in\{i,j\}}(A^{-1}r)_a w_a.
\end{equation*}
To see which direction $u_{ij,k}$ represents, compute 
\begin{align*}
\langle u_{ij,k}, w_i \rangle
&= \left\langle w_k - \sum_{a\in\{i,j\}} (A^{-1} r)_a w_a,\; w_i \right\rangle \\
&= \langle w_k, w_i \rangle - \sum_{a\in\{i,j\}} (A^{-1} r)_a \langle w_a, w_i \rangle \\
&= - M_{ik} + \sum_{a\in\{i,j\}} (A^{-1} r)_a A_{ai} \\
&=0.
\end{align*}
The same calculation gives $\langle u_{ij,k}, w_j \rangle=0$. 
Hence $u_{ij,k}$ is orthogonal to $\operatorname{span}(w_i,w_j)$ and in particular to $Y_{\{i,j\}}$.
Its norm is
\begin{equation}\label{eq:f15}
\begin{aligned}
 \langle u_{ij,k},u_{ij,k}\rangle
 &=-M_{kk}+2r^TA^{-1}r-(A^{-1}r)^TA(A^{-1}r)\\
 &=-M_{kk}+r^TA^{-1}r=\frac{Q_{\widehat l}}{E_{ij}}>0,
\end{aligned}
\end{equation}
where (\ref{eq:f12}) is used.
By (\ref{eq:thomas-center-innerproducts2}) and (\ref{Eq:f14}), we have
\begin{equation}\label{eq:thomas-edge-face-norm}
\begin{aligned}
t_{ijk}
&=-\langle Y_{\widehat{l}},Y_{\widehat{l}}\rangle
=-\langle Y_{\{i,j\}} + b_k^{(l)} u_{ij,k},\, Y_{\{i,j\}} + b_k^{(l)} u_{ij,k}\rangle \\
&=-\langle Y_{\{i,j\}},Y_{\{i,j\}}\rangle
- \big(b_k^{(l)}\big)^2 \langle u_{ij,k},u_{ij,k}\rangle \\
&= t_{ij} - \big(b_k^{(l)}\big)^2 \frac{ Q_{\widehat{l}}}{E_{ij}},
\end{aligned}
\end{equation}
where the last line uses (\ref{eq:f15}).
Assume now $t_{ijk}>0$.
By (\ref{eq:f15}), define the unit vector
\begin{equation}\label{eq:f22}
n_{ij,k}=u_{ij,k}\sqrt{\frac{E_{ij}}{Q_{\widehat l}}}.
\end{equation}
Since $\langle u_{ij,k},w_k\rangle=\frac{Q_{\widehat l}}{E_{ij}}>0$,
the normal $n_{ij,k}$ points to the side of the geodesic $p_ip_j$ containing $p_k$.
Equations (\ref{eq:f16}), (\ref{Eq:f14}), and \eqref{eq:f22} give
\begin{equation}\label{eq:f17}
\begin{aligned}
z_{\widehat{l}}
&=\frac{Y_{\widehat{l}}}{\sqrt{t_{ijk}}}
=\frac{Y_{\{i,j\}}}{\sqrt{t_{ijk}}}+\frac{b_k^{(l)}u_{ij,k}}{\sqrt{t_{ijk}}}\\
&=\frac{Y_{\{i,j\}}}{\sqrt{t_{ijk}}}
+ b_k^{(l)}\sqrt{\frac{Q_{\widehat{l}}}{E_{ij}\,t_{ijk}}}\,n_{ij,k}\\
&=\sqrt{\frac{t_{ij}}{t_{ijk}}}\, z_{\{i,j\}}
+ b_k^{(l)}\sqrt{\frac{Q_{\widehat{l}}}{E_{ij}\,t_{ijk}}}\,n_{ij,k}.
\end{aligned}
\end{equation}
Define the signed height $h_{ij,k}$ by 
\begin{equation*}
z_{\widehat l}=\cosh h_{ij,k}\,z_{\{i,j\}}+\sinh h_{ij,k}\,n_{ij,k},
\end{equation*}
with positive sign on the side containing $p_k$.
Comparison with \eqref{eq:f17} yields
\begin{equation}\label{eq:thomas-edge-face-height}
\cosh h_{ij,k}=\sqrt{\frac{t_{ij}}{t_{ijk}}},\quad
\sinh h_{ij,k}=b_k^{(l)}\sqrt{\frac{Q_{\widehat l}}{E_{ij}t_{ijk}}},\quad
\tanh h_{ij,k}=b_k^{(l)}\sqrt{\frac{Q_{\widehat l}}{E_{ij}t_{ij}}}.
\end{equation}

For the face-to-tetrahedron step, apply the block inverse \eqref{eq:f18} to $\kappa$ to obtain
\begin{equation}\label{eq:face-tetra-coefficients}
h_l=(H\kappa)_{l}=H_{ll}(\kappa_l-M_{l,\widehat l}F^{(l)}\kappa_{\widehat l}),\qquad
h_{\widehat l}=(H\kappa)_{\widehat l}=F^{(l)}\kappa_{\widehat l}-F^{(l)}M_{\widehat l,l}h_l.
\end{equation}
With $u_{ijk,l}=w_l-\sum_{a\in\widehat l}(F^{(l)}M_{\widehat l,l})_aw_a$, equations \eqref{eq:thomas-tI}, \eqref{eq:face-tetra-schur} and \eqref{eq:face-tetra-coefficients} imply
\begin{equation}\label{eq:face-tetra-orthogonal}
\begin{aligned}
Y_\sigma-Y_{\widehat l}&=h_lu_{ijk,l},\\
\bigl(\langle u_{ijk,l},w_a\rangle\bigr)_{a\in\widehat l}
 &=-M_{\widehat l,l}+M_{\widehat l}F^{(l)}M_{\widehat l,l}=0,\\
\langle u_{ijk,l},u_{ijk,l}\rangle
 &=-M_{l,l}+M_{l,\widehat l}F^{(l)}M_{\widehat l,l}
 =\frac q{Q_{\widehat l}}.
\end{aligned}
\end{equation}
Therefore, by \eqref{eq:thomas-center-innerproducts2},
\begin{equation}\label{eq:thomas-face-tetrahedron-norm}
t_\sigma=-\langle Y_\sigma,Y_\sigma\rangle
=t_{ijk}-h_l^2\frac q{Q_{\widehat l}}.
\end{equation}
If $t_\sigma>0$, then \eqref{eq:thomas-face-tetrahedron-norm} also gives $t_{ijk}>0$.
The vector 
\begin{equation*}
n_{ijk,l}=u_{ijk,l}\sqrt{\frac{Q_{\widehat l}}{q}} 
\end{equation*}
is the unit normal to the face, oriented toward $p_l$.
Writing 
\begin{equation*}
z_\sigma=\cosh h_{ijk,l}\,z_{\widehat l}+\sinh h_{ijk,l}\,n_{ijk,l},
\end{equation*}
and normalizing \eqref{eq:face-tetra-orthogonal}, we obtain
\begin{equation}\label{eq:thomas-face-tetrahedron-height}
\cosh h_{ijk,l}=\sqrt{\frac{t_{ijk}}{t_\sigma}},\quad
\sinh h_{ijk,l}=h_l\sqrt{\frac q{Q_{\widehat l}\ t_\sigma}},\quad
\tanh h_{ijk,l}=h_l\sqrt{\frac q{Q_{\widehat l}\ t_{ijk}}}.
\end{equation}
In particular, the signs of $h_{ij,k}$ and $h_{ijk,l}$ are the signs of $b_k^{(l)}$ and $h_l$, respectively. 
Note that the coefficients $b_k^{(l)}$ and $h_l$ themselves are not distances.

\begin{proposition}\label{prop:center-domain}
For an admissible tetrahedron,
\begin{equation}\label{eq:center-domain-reduced}
\Omega_{\rm cen}^\sigma
=\{f\in\Omega_\sigma\mid t_\sigma>0\}
=\{f\in\Omega_\sigma\mid q+\det P>0\}.
\end{equation}
\end{proposition}
\begin{proof}
Equations \eqref{eq:thomas-edge-face-norm} and \eqref{eq:thomas-face-tetrahedron-norm} require no sign assumption on the quantities $t_\tau$.
They show that $t_{ij}\ge t_{ijk}\ge t_\sigma$ for every incident edge and face.
Since $t_{\{i\}}=c_i^2>0$, positivity of $t_\sigma$ is equivalent to positivity of every $t_\tau$ in \eqref{eq:thomas-center-domain}.
Applying \eqref{eq:rank-one-determinant} to the invertible matrix $M$ gives
\begin{equation*}
\det P=\det(M-\kappa\kappa^T)=\det M\,(1-\kappa^TH\kappa)=-q(1-t_\sigma).
\end{equation*}
This implies $qt_\sigma=q+\det P$.
As $q>0$, the second equality in \eqref{eq:center-domain-reduced} follows.
\end{proof}
The vectors $Y_\tau$ and their norm identities remain well-defined outside $\Omega_{\rm cen}^\sigma$. 
Their interpretation by real signed heights requires positivity of the corresponding quantities $t_\tau$.

\subsection{Comparison with Thomas's variation formulas}

Table~\ref{Table} records the notation needed to compare our formulas with \cite[Chapter~6]{Thomas}.

\begin{center}
\begin{minipage}{\linewidth}
\centering\small
\refstepcounter{table}\label{Table}
\textsc{Table~\thetable.} Notation in Thomas's formulas.\par\medskip
\begin{tabular}{@{}l@{\qquad}l@{\qquad}l@{}}
\hline
Object & This paper & Thomas \\ \hline
Vertex weight, parameter & $\varepsilon_i$, $f_i$ & $\alpha_i$, $f_i$ \\
Dihedral angle, face angle & $\beta_{ij}$, $\theta_i^{jl}$ & $\alpha_{ij,kl}$, $\alpha_{i,jl}$ \\
Partial edge length & $d_{ij}$ & $d_{ij}$ \\
Dihedral-angle deficit & $K_{ij}$ & $K_{ij}^{\mathrm{Th}}/\ell_{ij}$ \\
Vertex curvature & $\calK_i^{(f)}$ & $K_i$ \\
Length Jacobian & $D_f^T$ & $J(L_\sigma)$ \\
Angle Jacobian & $J$ & $J(A_\sigma)$ \\
Restricted Jacobian & $\Lambda_f=D_fJD_f^T$ & $M$ in Proposition~38 \\
Scaled Gram matrix & $M=P+\kappa\kappa^T$ & --- \\
Subsimplex center & $z_\tau$ & $C[\tau]$ \\
\hline
\end{tabular}
\end{minipage}
\end{center}
In particular, Thomas's edge curvature is $K_{ij}^{\rm Th}=\ell_{ij}K_{ij}$ in \cite[Definition~21, p.~75]{Thomas}. 
His expression for the vertex curvature agrees with $\calK_i^{(f)}$ by \eqref{eq:f20}. 
Since the edge centers are always timelike by \eqref{eq:f25}, the equation \eqref{eq:f20} extends to the full admissible space for the edge length formula \eqref{eq:length}.

\begin{proposition}[{\cite[Proposition~29]{Thomas}}]\label{prop:thomas-comparison}
For $f\in\Omega_{\mathrm{cen}}^\sigma$ and distinct vertices $i,j,k,l$, one has
\begin{align}
\frac{\partial\beta_{ij}}{\partial f_l}
&=\frac{\tanh h_{ijl,k}}
 {\cosh h_{il,j}\cosh d_{li}\sin\theta_i^{jl}\sinh \ell_{il}},
\label{eq:thomas-621}\\
\frac{\partial\beta_{il}}{\partial f_l}
&=\frac{-1}{\cosh d_{li}\sinh \ell_{il}}
 \left(\cot\theta_i^{jl}\frac{\tanh h_{ijl,k}}{\cosh h_{il,j}}
      +\cot\theta_i^{kl}\frac{\tanh h_{ikl,j}}{\cosh h_{il,k}}\right),
\label{eq:6.2.2}
\end{align}
and
\begin{equation}\label{eq:6.2.3}
\begin{aligned}
\tanh d_{ij}&\frac{\partial \beta_{ij}}{\partial f_l}
+ \tanh d_{ik}\frac{\partial \beta_{ik}}{\partial f_l}
+ \tanh d_{il}\frac{\partial \beta_{il}}{\partial f_l}\\
&= \frac{1}{\cosh d_{il}\cosh d_{li}\sinh \ell_{il}}
\left[\frac{\tanh h_{il,j}}{\cosh h_{il,j}}\tanh h_{ijl,k}
+ \frac{\tanh h_{il,k}}{\cosh h_{il,k}}\tanh h_{ikl,j}
\right].
\end{aligned}
\end{equation}
These are Thomas's equations~(6.2.1)--(6.2.3), with
$\frac{\tanh d}{\sinh d}$ replaced by its smooth extension $\frac{1}{\cosh d}$ in the first two formulas.
This includes $d_{li}=0$.
\end{proposition}
\begin{proof}
Equations~\eqref{eq:thomas-edge-dictionary}, \eqref{eq:thomas-edge-face-height}, \eqref{eq:thomas-face-tetrahedron-height} and \eqref{eq:thomas-face-angle-dictionary} give
\begin{equation*}
\begin{aligned}
\cosh h_{il,j}\cosh d_{li}
 &=\sqrt{\frac{t_{il}}{t_{ijl}}}\frac{c_l}{\sqrt{t_{il}}}
 =\frac{c_l}{\sqrt{t_{ijl}}},\\
\sin\theta_i^{jl}\sinh \ell_{il}
 &=\frac{\sqrt{Q_{\widehat k}}}{s_i\sqrt{E_{ij}E_{il}}}
   s_is_l\sqrt{E_{il}}
 =\frac{s_l\sqrt{Q_{\widehat k}}}{\sqrt{E_{ij}}},\\
\tanh h_{ijl,k}&=h_k\sqrt{\frac q{Q_{\widehat k}t_{ijl}}}.
\end{aligned}
\end{equation*}
Hence the right-hand side of \eqref{eq:thomas-621} equals
\begin{equation*}
h_k\sqrt{\frac q{Q_{\widehat k}t_{ijl}}}
\frac{\sqrt{t_{ijl}}}{c_l}
\frac{\sqrt{E_{ij}}}{s_l\sqrt{Q_{\widehat k}}}
=\frac{h_k\sqrt{qE_{ij}}}{s_lc_lQ_{\widehat k}}
=\frac{\partial\beta_{ij}}{\partial f_l},
\end{equation*}
where the last equality is \eqref{eq:thomas-nonendpoint-algebraic}.
Substitution of \eqref{eq:thomas-621} and the corresponding identity with $j$ and $k$ interchanged into \eqref{eq:thomas-endpoint-cosine} gives \eqref{eq:6.2.2}.

For \eqref{eq:6.2.3}, equations~\eqref{eq:f20}, \eqref{eq:f5}, \eqref{eq:C} and \eqref{eq:Coff} imply
\begin{equation}\label{eq:thomas-compressed-entry}
\sum_{a\ne i}\tanh d_{ia}\frac{\partial\beta_{ia}}{\partial f_l}
=\sum_{a\ne i}\frac{\partial \ell_{ia}}{\partial f_i}
                     \frac{\partial\beta_{ia}}{\partial f_l}
 =(\Lambda_f)_{il}
=\frac{\sqrt q}{s_is_lc_ic_lE_{il}}
       \bigl(h_kb_j^{(k)}+h_jb_k^{(j)}\bigr).
\end{equation}
By \eqref{eq:thomas-edge-dictionary} and \eqref{eq:E}, the prefactor on the right-hand side of \eqref{eq:6.2.3} is
\begin{equation}\label{eq:thomas-third-prefactor}
\frac1{\cosh d_{il}\cosh d_{li}\sinh \ell_{il}}
=\frac{t_{il}}{s_is_lc_ic_l\sqrt{E_{il}}}.
\end{equation}
Equations~\eqref{eq:thomas-edge-face-height} and
\eqref{eq:thomas-face-tetrahedron-height} give
\begin{equation*}
\frac{\tanh h_{il,j}}{\cosh h_{il,j}}\tanh h_{ijl,k}
=b_j^{(k)}\sqrt{\frac{Q_{\widehat k}}{E_{il}t_{il}}}
 \sqrt{\frac{t_{ijl}}{t_{il}}}
 h_k\sqrt{\frac q{Q_{\widehat k}t_{ijl}}}
=\frac{h_kb_j^{(k)}\sqrt q}{t_{il}\sqrt{E_{il}}}.
\end{equation*}
Adding the corresponding identity with $j$ and $k$ interchanged and multiplying by \eqref{eq:thomas-third-prefactor} recovers \eqref{eq:thomas-compressed-entry}.
\end{proof}

\begin{example}\label{Ex: 1}
We give an example to show that the real-center domain can be a proper subset of the admissible space, even under the structure conditions \eqref{eq:edgecondition} and \eqref{eq:facecondition}. 
Take $\varepsilon_i=0$, $\eta_{ij}=1$, and
\begin{equation*}
\kappa=(1/2,1/2,2,2)^T,\qquad s=(2,2,1/2,1/2)^T.
\end{equation*}
Then $\cosh \ell_{12}=5$, $\cosh \ell_{34}=5/4$, and the four remaining edge cosines are $2$. 
Hence the face triangles are nondegenerate.
Direct calculation gives
\begin{equation*}
\begin{gathered}
M=\begin{pmatrix}
1/4&5/4&2&2\\5/4&1/4&2&2\\2&2&4&5\\2&2&5&4
\end{pmatrix},\qquad
q=\frac52,\qquad
h=\left(\frac75,\frac75,-\frac25,-\frac25\right)^T,\\
(Q_{\widehat1},Q_{\widehat2},Q_{\widehat3},Q_{\widehat4})
=\left(\frac{23}4,\frac{23}4,2,2\right).
\end{gathered}
\end{equation*}
The positive face determinants and $q>0$ establish admissibility. The corresponding values of $t$ are
\begin{equation*}
t_\sigma=\kappa^Th=-\frac15,\qquad
(t_{\widehat1},t_{\widehat2},t_{\widehat3},t_{\widehat4})
=\left(\frac{15}{23},\frac{15}{23},0,0\right).
\end{equation*}
The tetrahedral center vector is therefore spacelike, while two face center vectors are lightlike. 
The formulas of Section \ref{sec:variation} apply at this metric, whereas the real heights in Proposition~\ref{prop:thomas-comparison} are undefined.
\end{example}

\subsection{The diagonal identity from the first variation of edge lengths}\label{Subsec: new}

The weighted sum in \eqref{eq:intro-strong} has two geometric explanations.
When the dual centers are real, the two faces meeting along the edge each contribute zero to the sum.
For a general family satisfying the first-order hypothesis of Theorem~\ref{thm: new2}, a radial motion fixes all three dihedral angles at a chosen vertex.
We give both arguments for a single nondegenerate compact tetrahedron $\sigma$.

\subsubsection{Cancellation in Thomas's angle variation formulas}

\begin{convention}\label{convention}
For the first argument, we use the following relations for Thomas's hyperbolic conformal variations \cite[Definitions~14 and~15]{Thomas}.
\begin{enumerate}
\item[(i)] The partial edge lengths $d_{ab}$ are finite and real, and
\begin{equation}\label{eq:add}
\ell_{ab}=d_{ab}+d_{ba}>0.
\end{equation}
\item[(ii)] Each $\ell_{ab}$ depends only on $f_a,f_b$, and
\begin{equation}\label{eq:axiom}
\frac{\partial\ell_{ab}}{\partial f_a}=\tanh d_{ab},\qquad
\frac{\partial\ell_{ab}}{\partial f_b}=\tanh d_{ba},\qquad
\frac{\partial d_{ab}}{\partial f_s}=0\quad(s\notin\{a,b\}).
\end{equation}
\item[(iii)] On every face $\{a,b,c\}$,
\begin{equation}\label{eq:compat}
\cosh d_{ab}\cosh d_{bc}\cosh d_{ca}
=\cosh d_{ba}\cosh d_{cb}\cosh d_{ac}.
\end{equation}
\end{enumerate}
\end{convention}
These relations alone do not assert that the face or tetrahedron centers lie in hyperbolic space. 
Fix a parameter value $f^*$ and set
\begin{equation*}
r_{ab}:=\frac{\cosh d_{ab}}{\cosh d_{ba}}>0.
\end{equation*}
Equation \eqref{eq:compat} shows that $r_{ab}r_{bc}r_{ca}=1$, and $r_{ba}=r_{ab}^{-1}$.
Fix a base vertex $o$, take $c_o=1$ and set $c_a=r_{ao}$ for $a\ne o$.
For $a,b\ne o$, on the face $\{a,b,o\}$, we have
\begin{equation*}
r_{ab} = \frac{1}{r_{bo} r_{oa}}= r_{ob} r_{ao}=\frac{c_a}{c_b}.
\end{equation*}
Thus, for every ordered edge,
\begin{equation}\label{eq:ratio}
\frac{\cosh d_{ab}}{\cosh d_{ba}}=\frac{c_a}{c_b}.
\end{equation}
These ratios determine the four positive factors up to a common multiple.
For the family \eqref{eq:length}, the factors $c_i$ in \eqref{eq:scg} have these ratios wherever the partial lengths are real, by \eqref{eq:thomas-edge-dictionary}; see \eqref{eq:f34}.
However, this particular form is not required for the argument below. 
 
\begin{lemma}\label{lem:triangle}
In a hyperbolic face $\{i,j,k\}$,
\begin{equation}\label{eq:triangle}
 \frac{\cot\theta_j^{ik}}{\sinh \ell_{ij}}
 +\coth \ell_{ij}\cot\theta_i^{jk}
 =\frac{\coth \ell_{ik}}{\sin\theta_i^{jk}}.
\end{equation}
\end{lemma}
\begin{proof}
The hyperbolic sine and cosine laws give
\begin{equation*}
\frac{\sin\theta_j^{ik}}{\sinh \ell_{ik}}
=\frac{\sin\theta_i^{jk}}{\sinh \ell_{jk}},\qquad
\cos\theta_j^{ik}
=\frac{\cosh \ell_{ij}\cosh \ell_{jk}-\cosh \ell_{ik}}{\sinh \ell_{ij}\sinh \ell_{jk}},
\end{equation*}
and
\begin{equation*}
\cosh \ell_{jk}=\cosh \ell_{ij}\cosh \ell_{ik}-\sinh \ell_{ij}\sinh \ell_{ik}\cos\theta_i^{jk}.
\end{equation*}
Consequently,
\begin{align*}
 \frac{\cot\theta_j^{ik}}{\sinh \ell_{ij}}
 &=\frac{\cosh \ell_{ij}\cosh \ell_{jk}-\cosh \ell_{ik}}
 {\sinh^2 \ell_{ij}\sinh \ell_{ik}\sin\theta_i^{jk}}\\
 &=\frac{\sinh^2 \ell_{ij}\cosh \ell_{ik}
 -\cosh \ell_{ij}\sinh \ell_{ij}\sinh \ell_{ik}\cos\theta_i^{jk}}
 {\sinh^2 \ell_{ij}\sinh \ell_{ik}\sin\theta_i^{jk}}\\
 &=\frac{\coth \ell_{ik}-\coth \ell_{ij}\cos\theta_i^{jk}}
 {\sin\theta_i^{jk}}.
\end{align*}
Rearranging proves \eqref{eq:triangle}.
\end{proof}

\begin{theorem}\label{thm: new1}
Suppose that Convention~\ref{convention} holds and that the dual centers of the edges, faces and tetrahedron are real hyperbolic points at $f^*$.
With the factors $c_a$ from \eqref{eq:ratio}, the following identity holds at $f^*$ for every ordered pair $i\ne j$:
\begin{equation}\label{eq:strong-intro}
\sum_{b\in\sigma}c_b\cosh \ell_{ib}\,
\frac{\partial\beta_{ij}}{\partial f_b}=0,\qquad \ell_{ii}:=0.
\end{equation}
\end{theorem}
\begin{proof}
Let $O_\tau$ be the dual center of the face $\tau=\{i,j,k\}$, and set
\begin{equation*}
R_a^\tau:=\cosh\operatorname{dist}(v_a,O_\tau)>0\qquad(a\in\tau).
\end{equation*}
The perpendicular from $O_\tau$ to the geodesic containing $\{a,b\}$ meets it at the edge center. 
The hyperbolic right-triangle identity yields
\begin{equation}\label{eq:Rfactor}
R_a^\tau=\cosh d_{ab}\cosh h_{ab,c},\qquad
R_b^\tau=\cosh d_{ba}\cosh h_{ab,c},
\quad \{a,b,c\}=\tau.
\end{equation}
This formula \eqref{eq:Rfactor} remains valid for partial edge lengths and  signed heights, since $\cosh$ is even.
Equations \eqref{eq:ratio} and \eqref{eq:Rfactor} imply
\begin{equation*}
\frac{R_a^\tau}{R_b^\tau}=\frac{c_a}{c_b}.
\end{equation*}
Hence, there is a common number $\rho_\tau>0$ independent of the vertices within the face, such that
\begin{equation}\label{eq:rho}
R_a^\tau=\rho_\tau c_a\qquad (a\in\tau).
\end{equation}

Fix the edge $\{i,j\}$ and write its adjacent faces as $\tau=\{i,j,k\}$ and $\tau'=\{i,j,l\}$. 
Thomas's formula \cite[Proposition~29]{Thomas}, in the notation of \eqref{eq:6.2.2}, splits each endpoint derivative into contributions from the faces $\tau$ and $\tau'$.
By \eqref{eq:Rfactor}, the contributions from $\tau$ are
\begin{equation}\label{eq:end-i}
 \left(\frac{\partial\beta_{ij}}{\partial f_i}\right)_\tau
 =-\frac{\tanh h_{ijk,l}\cot\theta_j^{ik}}
 {\cosh d_{ij}\sinh \ell_{ij}\cosh h_{ij,k}}
 =-\frac{\tanh h_{ijk,l}\cot\theta_j^{ik}}{R_i^\tau\sinh \ell_{ij}}
\end{equation}
and
\begin{equation}\label{eq:end-j}
 \left(\frac{\partial\beta_{ij}}{\partial f_j}\right)_\tau
 =-\frac{\tanh h_{ijk,l}\cot\theta_i^{jk}}
 {\cosh d_{ji}\sinh \ell_{ij}\cosh h_{ij,k}}
 =-\frac{\tanh h_{ijk,l}\cot\theta_i^{jk}}{R_j^\tau\sinh \ell_{ij}}.
\end{equation}
Here the subscript $\tau$ merely labels the corresponding summand in the original formula, not a separate derivative.
Equation (\ref{eq:thomas-621}) gives
\begin{equation}\label{eq:nonend}
\frac{\partial\beta_{ij}}{\partial f_k}
=\frac{\tanh h_{ijk,l}}{\cosh h_{ik,j}\cosh d_{ki}\sin\theta_{i}^{jk}\sinh \ell_{ik}}
=\frac{\tanh h_{ijk,l}}{R^\tau_k\sin\theta_{i}^{jk}\sinh \ell_{ik}}.
\end{equation}
This derivative is attributed entirely to face $\tau$, and the derivative with respect to $f_l$ is attributed to the other face $\tau'$.

Set
\begin{equation*}
\mathcal S_{ij}^{(i)}:=\sum_{b\in\sigma}c_b\cosh \ell_{ib}\frac{\partial\beta_{ij}}{\partial f_b}.
\end{equation*}
Using \eqref{eq:end-i}--\eqref{eq:nonend} together with $\frac{c_a}{R_a}=\frac{1}{\rho_\tau}$ in \eqref{eq:rho}, the contribution of face $\tau$ to this sum is
\begin{equation*}
\begin{aligned}
\bigl(\mathcal S_{ij}^{(i)}\bigr)_\tau
&=-\frac{c_i\tanh h_{ijk,l}\cot\theta_{j}^{ik}}{R^\tau_i\sinh \ell_{ij}}-\frac{c_j\cosh \ell_{ij}\,\tanh h_{ijk,l}\cot\theta_{i}^{jk}}{R^\tau_j\sinh \ell_{ij}}+\frac{c_k\cosh \ell_{ik}\,\tanh h_{ijk,l}}{R^\tau_k\sin\theta_{i}^{jk}\sinh \ell_{ik}}\\
&=\frac{\tanh h_{ijk,l}}{\rho_\tau}\left[-\frac{\cot\theta_{j}^{ik}}{\sinh \ell_{ij}}-\coth \ell_{ij}\cot\theta_{i}^{jk}+\frac{\coth \ell_{ik}}{\sin\theta_{i}^{jk}}\right]=0,
\end{aligned}
\end{equation*}
where the last equality follows from \eqref{eq:triangle}. 
The contribution from $\tau'$ vanishes by the same calculation, which proves \eqref{eq:strong-intro}.
\end{proof}

For any family with endpoint-local first derivatives, the chain rule gives 
\begin{equation}\label{eq:lambda}
\lambda_{ab}:=(\Lambda_f)_{ab}
=\sum_{s\in\sigma\setminus\{a\}}
\frac{\partial\ell_{as}}{\partial f_a}\,
\frac{\partial\beta_{as}}{\partial f_b}.
\end{equation}
Since $\frac{\partial\ell_{as}}{\partial f_a}=\tanh d_{as}$ by Convention~\ref{convention},
equations \eqref{eq:strong-intro} and \eqref{eq:lambda} gives
\begin{equation}\label{eq:rowsum}
0=\sum_{j\ne i}\tanh d_{ij}
\sum_{b\in\sigma}c_b\cosh \ell_{ib}\frac{\partial\beta_{ij}}{\partial f_b}
=\sum_{b\in\sigma}c_b\cosh \ell_{ib}\lambda_{ib}
=c_i\lambda_{ii}+\sum_{b\ne i}c_b\cosh\ell_{ib}\lambda_{ib}.
\end{equation}
Multiplying by $c_i$ yields
\begin{equation}\label{eq:target}
c_i^2\lambda_{ii}=-\sum_{b\ne i}\cosh\ell_{ib}\,c_ic_b\lambda_{ib}.
\end{equation}
This prove (\ref{eq:Lambda_f_identity}).
For $W=\diag(c_a)$ and $C=-W\Lambda_fW$, this is \eqref{eq:Cdiag}.
The derivation does not use explicit formulas for edge lengths, or derivatives of $c_i$, only the first derivatives in \eqref{eq:lambda}.

\subsubsection{Radial motion}

Theorem \ref{thm: new2} follows from the following theorem, which establishes the identity \eqref{eq:strong-intro} directly from the first variation of the edge lengths and does not require the face or tetrahedron centers to lie in hyperbolic space.

\begin{theorem}\label{thm:general}
Let $U\subset\mathbb R^\sigma$ be open, and let $\ell(f)$ be a $C^1$ family of six edge lengths realizing nondegenerate compact hyperbolic tetrahedra.
At $f^*\in U$, suppose that $\frac{\partial\ell_{ab}}{\partial f_s}=0$ for $s\notin\{a,b\}$ and that there are numbers $c_a>0$ such that
\begin{equation}\label{eq:minimal}
\sinh \ell_{ab}\frac{\partial \ell_{ab}}{\partial f_a}
=\cosh \ell_{ab}-\frac{c_b}{c_a}
\qquad(a\ne b)
\end{equation}
for every ordered edge at $f^*$.
Then \eqref{eq:strong-intro} and \eqref{eq:target} hold at $f^*$.
\end{theorem}
\begin{proof}
Fix a vertex $i$ and a parameter value $f^*$. Define
\begin{equation}\label{eq:direction}
\dot{f}_a = c_a G_{ia}, \quad G_{ab} = \cosh \ell_{ab}, \quad G_{aa}=1.
\end{equation}
Here \eqref{eq:direction} specifies a single tangent vector at $f^*$. 
It is realized by the linear path $f(t)=f^*+t(c_aG_{ia})_{a\in\sigma}$ for sufficiently small $|t|$.
Since $\frac{\partial\ell_{ab}}{\partial f_s}=0$ for $s\notin\{a,b\}$, 
we have $\dot{\ell}_{ab} = \frac{\partial \ell_{ab}}{\partial f_a}\,\dot{f}_a + \frac{\partial \ell_{ab}}{\partial f_b}\,\dot{f}_b$.
Differentiating $G_{ab}=\cosh\ell_{ab}$ gives
\begin{equation*}
\dot{G}_{ab} = \sinh\ell_{ab}\,\dot{\ell}_{ab} 
= \left(\sinh\ell_{ab}\frac{\partial \ell_{ab}}{\partial f_a}\right)\dot{f}_a +\left(\sinh\ell_{ab}\frac{\partial \ell_{ab}}{\partial f_b}\right)\dot{f}_b.
\end{equation*}
Substitution of \eqref{eq:minimal} and \eqref{eq:direction} gives 
\begin{equation}\label{eq:Gdot}
\begin{aligned}
\dot{G}_{ab}
&= \left(G_{ab}-\frac{c_b}{c_a}\right)c_a G_{ia} + \left(G_{ab}-\frac{c_a}{c_b}\right)c_b G_{ib} \\
&= c_a\left(G_{ab}G_{ia} - G_{ib}\right) + c_b\left(G_{ab}G_{ib} - G_{ia}\right).
\end{aligned}
\end{equation}
In particular,
\begin{equation}\label{eq:radial-speed}
\dot G_{ib}=c_b\sinh^2\ell_{ib},\qquad
\dot\ell_{ib}=c_b\sinh\ell_{ib}.
\end{equation}

We realize the same length variation by a radial motion. 
Keep the vertex $i$ fixed and move each remaining vertices $a\ne i$ along its original geodesic ray from $i$
with radial distance $r_a$ and initial speed
\begin{equation}\label{eq:radial}
\dot r_a=c_a\sinh r_a,\qquad r_a(0)=\ell_{ia}.
\end{equation}
This prescribes the three edges length derivatives incident to $i$ in \eqref{eq:radial-speed}.
For sufficiently small time, the tetrahedron remains nondegenerate.
The angle $\theta_i^{ab}$ between any two rays is fixed. 
For $a,b\ne i$, set $S_{ia}=\sinh r_a$ and $S_{ib}=\sinh r_b$, and use the hyperbolic cosine law to write
\begin{equation*}
G_{ab}=G_{ia}G_{ib}-S_{ia}S_{ib}\cos\theta_i^{ab}.
\end{equation*}
Differentiating along the radial motion gives
\begin{align*}
 \dot G_{ab}
 &=c_aS_{ia}^2G_{ib}+c_bS_{ib}^2G_{ia}
   -(c_aG_{ia}+c_bG_{ib})S_{ia}S_{ib}\cos\theta_i^{ab}\\
 &=c_a(G_{ia}G_{ab}-G_{ib})
   +c_b(G_{ib}G_{ab}-G_{ia}).
\end{align*}
This coincides exactly with \eqref{eq:Gdot}. 
Therefore, this radial motion and \eqref{eq:direction} have the same derivatives on all six edges.

The radial motion fixes the geodesic planes of all faces containing $i$, hence also the interior dihedral angle $\beta_{ij}$ for each $j\ne i$.
At a nondegenerate compact tetrahedron, the dihedral angles are smooth functions of its six edge lengths. Therefore, along \eqref{eq:direction},
\begin{equation*}
0=\dot\beta_{ij}=\sum_{b\in\sigma}\frac{\partial\beta_{ij}}{\partial f_b}\dot f_b
=\sum_{b\in\sigma}c_bG_{ib}\frac{\partial\beta_{ij}}{\partial f_b}\qquad(j\ne i).
\end{equation*}
This proves \eqref{eq:strong-intro}. 
Multiplication by $\frac{\partial\ell_{ij}}{\partial f_i}$ and summation over $j\ne i$, as in \eqref{eq:rowsum}, give \eqref{eq:target}.
\end{proof}

\begin{remark}
For Thomas's partial edge lengths, the hypothesis \eqref{eq:minimal} follows from the edge addition rule. 
At any parameter satisfying Convention~\ref{convention}, by the same calculation in \eqref{eq:f26}, equations \eqref{eq:add} and \eqref{eq:ratio} give
\begin{equation*}
\cosh \ell_{ab}-\sinh \ell_{ab}\tanh d_{ab}=\frac{c_b}{c_a}.
\end{equation*}
Equation~\eqref{eq:axiom} now gives \eqref{eq:minimal}, regardless of the positions of the face and tetrahedron centers. 
For the explicit family \eqref{eq:length}, the same relation follows by differentiating $\cosh\ell_{ab}=c_ac_b+\eta_{ab}s_as_b$ throughout the admissible space.
Thus Theorem~\ref{thm:general} recovers \eqref{eq:Cdiag} and \eqref{eq:Lambda_f_identity} at every point of $\Omega_\sigma$, including points outside $\Omega_{\mathrm{cen}}^\sigma$.
\end{remark}

\begin{example}
We give an example to show the condition \eqref{eq:minimal} also allows length variations for which even real partial edge lengths are unavailable.
Let $c=(1,4,1,1)$, and define a symmetric matrix $G(f)$ near $f=0$ by $G_{aa}=1$ and
\begin{equation*}
G_{ab}(f)=2+\left(2-\frac{c_b}{c_a}\right)f_a+\left(2-\frac{c_a}{c_b}\right)f_b\qquad(a\ne b).
\end{equation*}
At $f=0$, these entries are the Gram data of a regular hyperbolic tetrahedron with $\cosh\ell=2$.
The admissible length set is open, so $\ell_{ab}(f)=\arcosh G_{ab}(f)$ defines a family of admissible lengths near $0$.
At $f=0$, its endpoint derivatives satisfy \eqref{eq:minimal}, but $\frac{\partial\ell_{12}}{\partial f_1}=-\frac{2}{\sqrt3}<-1$, whereas $|\tanh d_{12}|<1$ for finite real $d_{12}$. 
Theorem~\ref{thm:general} therefore applies at the origin even though no real partial edge length can realize that endpoint derivative.
\end{example}

\section{Definiteness of the Jacobian}\label{sec:definiteness}

By Theorem~\ref{thm:diagonal}, the diagonal of $C$ is determined by its off-diagonal entries via \eqref{eq:Cdiag}. 
We use their signs to prove that $C$ is positive definite and hence that the Jacobians are negative definite. 
The argument allows zero coefficients and extends the coefficient method of \cite[Lemma~3.9]{HXZ}.

\begin{lemma}\label{lem:negative-face-edges}
Under \eqref{eq:edgecondition} and \eqref{eq:facecondition}, a face contains at most one edge of negative weight.
\end{lemma}
\begin{proof}
Suppose that $\eta_{pa}<0$ and $\eta_{pb}<0$ in a face $\{p,a,b\}$.
By \eqref{eq:edgecondition}, $\varepsilon_p=\varepsilon_a=\varepsilon_b=1$. 
Applying \eqref{eq:facecondition} at $a$ and $b$ gives
\begin{equation*}
\eta_{pa}\eta_{ab}\ge-\eta_{pb}>0,\qquad
\eta_{pb}\eta_{ab}\ge-\eta_{pa}>0.
\end{equation*}
Thus $\eta_{ab}<0$, and $-1<\eta_{ab}<0$ by \eqref{eq:edgecondition}.
Multiplying the two inequalities and dividing by $\eta_{pa}\eta_{pb}>0$ yields $\eta_{ab}^{2}\geq1$.
This is a contradiction.
\end{proof}

\begin{lemma}\label{lem:positive_weights}
Assume \eqref{eq:edgecondition} and \eqref{eq:facecondition}. If an admissible metric on $\sigma$ satisfies
\begin{equation}\label{eq:key}
h_i\ge0\quad(i\in\sigma),\qquad b_l^{(k)}\ge0\quad(k,l\in\sigma,\ k\ne l),
\end{equation}
then $C$ is positive definite, and both $\Lambda_x$ and $\Lambda_f$ are negative definite.
\end{lemma}
\begin{proof}
We first show that each of $h$ and $b^{(k)}$ has at least two positive components. 
Let $\tau$ be either $\sigma$ or $\widehat{k}$, and let $y\ge0$ satisfy $M_\tau y=\kappa_\tau$.
The vectors $h$ and $b^{(k)}$ have this form by \eqref{eq:Hh} and \eqref{eq:face_inverse}. 
Since $\kappa_\tau\ne0$, we have $y\ne0$.
If $y$ had only one positive component, say $y_p$, then
\begin{equation*}
(\kappa_p^2-\varepsilon_p)y_p=\kappa_p, \qquad
(\kappa_a\kappa_p+\eta_{ap})y_p=\kappa_a \quad(a\in\tau\setminus\{p\}).
\end{equation*}
Eliminating $y_p$ gives
\begin{equation*}
\eta_{ap}\kappa_p=-\varepsilon_p\kappa_a.
\end{equation*}
If $\varepsilon_p=0$, this gives $\eta_{ap}=0$, contrary to \eqref{eq:edgecondition}.
If $\varepsilon_p=1$, then $\eta_{ap}<0$ for every $a\in\tau\setminus\{p\}$.
Since $|\tau|\ge3$, two such edges lie in a common face, contradicting Lemma~\ref{lem:negative-face-edges}.

For complementary pairs $\{i,j\}$ and $\{k,l\}$ in $\sigma$, write
\begin{equation}\label{eq:positive-coefficient}
m_{kl}=h_k b_l^{(k)}+h_l b_k^{(l)}\ge0.
\end{equation}
Thus $C_{ij}\le0$ by \eqref{eq:Coff}. Fix $i$. Choose $k\ne i$ with $h_k>0$. The vector $b^{(k)}$ has at least two positive components and is indexed by $\sigma\setminus\{k\}$, so there is an $l\notin\{i,k\}$ with $b_l^{(k)}>0$. For the remaining vertex $j$, \eqref{eq:positive-coefficient} yields
\begin{equation}\label{eq:strict-incident-coefficient}
m_{kl}\ge h_kb_l^{(k)}>0,\qquad C_{ij}<0.
\end{equation}
Since $C$ is symmetric, for $z\in\mathbb R^4$, \eqref{eq:Cdiag} gives
\begin{equation*}
\begin{aligned}
z^TCz
&=\sum_{i<j}(-C_{ij})
  \bigl[\cosh \ell_{ij}(z_i^2+z_j^2)-2z_iz_j\bigr]\\
&=\sum_{i<j}(-C_{ij})
  \bigl[(z_i-z_j)^2+(\cosh \ell_{ij}-1)(z_i^2+z_j^2)\bigr].
\end{aligned}
\end{equation*}
Every summand is nonnegative.
If $z\ne0$, choose $i$ with $z_i\ne0$ and then an incident edge with $C_{ij}<0$, as in \eqref{eq:strict-incident-coefficient}.
Thus $C>0$.
The congruences in \eqref{eq:C} give $\Lambda_x<0$ and $\Lambda_f<0$.
\end{proof}

\begin{remark}\label{rem:generalized-well-centered}
We call \eqref{eq:key} the \emph{generalized well-centered condition}. 
Its coefficients are defined throughout $\Omega_\sigma$. 
If \eqref{eq:key} holds, then $h\ge0$ and $Mh=\kappa\ne0$, so $t_\sigma=\kappa^Th=\sum_i\kappa_i h_i>0$. Proposition~\ref{prop:center-domain} places the metric in the real-center domain. There, \eqref{eq:thomas-edge-face-height} and \eqref{eq:thomas-face-tetrahedron-height} give
\[
 \operatorname{sgn}h_{ij,k}=\operatorname{sgn}b_k^{(l)},\qquad
 \operatorname{sgn}h_{ijk,l}=\operatorname{sgn}h_l .
\]
Thus \eqref{eq:key} is equivalent to the existence of real centers with all edge-to-face and face-to-tetrahedron heights nonnegative. Thomas requires these heights to be strictly positive in his definition of well-centeredness \cite[Definition~25, p.~100]{Thomas}.
\end{remark}

\begin{lemma}\label{lem:face_signs}
Assume \eqref{eq:edgecondition}, \eqref{eq:facecondition}, and
\begin{equation}\label{eq:Acondition}
\frA_i\le0\qquad(i\in\sigma).
\end{equation}
Then $\varepsilon_i=1$ at every vertex of $\sigma$ and $-1<\eta_{ij}\le1$ on every edge of $\sigma$. At every admissible parameter on $\sigma$, \eqref{eq:key} holds.
\end{lemma}
\begin{proof}
Consider a face $\{a,b,c\}$ opposite $d$, and write $u=\eta_{ab}$, $v=\eta_{ac}$, $w=\eta_{bc}$. 
If $\varepsilon_a=0$, then $u,v>0$ by \eqref{eq:edgecondition}. 
Equation \eqref{eq:frA} gives
\begin{equation*}
\frA_d=\varepsilon_bv^2+\varepsilon_cu^2+2uvw.
\end{equation*}
If $\varepsilon_b\varepsilon_c=0$, then $w>0$ by \eqref{eq:edgecondition}. 
If $\varepsilon_b=\varepsilon_c=1$, then the right-hand side equals $(u-v)^2+2(1+w)uv>0$ since $w>-1$. Either case contradicts \eqref{eq:Acondition}. 
Hence $\varepsilon_a=\varepsilon_b=\varepsilon_c=1$. 
Applying this to the four faces gives $\varepsilon\equiv1$, and \eqref{eq:edgecondition} now gives
$\eta_{ij}>-1$.

On the same face,
\begin{equation}\label{eq:large-edge-cofactor}
\frA_d=-1+u^2+v^2+w^2+2uvw .
\end{equation}
Suppose $u>1$. 
By Lemma~\ref{lem:negative-face-edges}, at most one of $v,w$ is negative. 
If $v,w\ge0$, \eqref{eq:large-edge-cofactor} gives $\frA_d\ge u^2-1>0$. 
Otherwise, interchange $v$ and $w$ if necessary so that $-1<v<0$ and $w\ge0$. 
Then
\begin{equation*}
\frA_d=(w+uv)^2+(1-v^2)(u^2-1)>0.
\end{equation*}
Again this contradicts \eqref{eq:Acondition}. 
Then $u\leq1$, and thus every edge weight is at most $1$.

Equation \eqref{eq:rank-one-determinant} and $P\adj(P)=(\det P)I$ give
\begin{equation*}
(\det M)\kappa=\bigl(\det P+\kappa^T\adj(P)\kappa\bigr)\kappa
=(P+\kappa\kappa^T)\adj(P)\kappa=M\adj(P)\kappa.
\end{equation*}
Since $M$ is invertible,
\begin{equation}\label{eq:f28}
h=M^{-1}\kappa=\frac{\adj(P)\kappa}{\det M}
=-\frac{\adj(P)\kappa}{q}.
\end{equation}
For $i\ne j$, define
\begin{equation*}
\frB_{ij}:=-(\adj P)_{ij}
=\eta_{ij}(\varepsilon_k\varepsilon_l-\eta_{kl}^2)
+\varepsilon_l\eta_{ik}\eta_{jk}+\varepsilon_k\eta_{il}\eta_{jl}
+\eta_{kl}(\eta_{ik}\eta_{jl}+\eta_{il}\eta_{jk}).
\end{equation*}
Since $\varepsilon\equiv1$ here, regrouping yields
\begin{equation}\label{eq:B-factorization}
\frB_{ij}=(\eta_{ik}+\eta_{il}\eta_{kl})(\eta_{jk}+\eta_{jl}\eta_{kl})
 +(1-\eta_{kl}^2)(\eta_{ij}+\eta_{il}\eta_{jl})\ge0,
\end{equation}
where the last inequality holds because each factor is nonnegative by \eqref{eq:facecondition} and $-1<\eta_{kl}\leq1$.
Hence, by \eqref{eq:f28},
\begin{equation*}
h_i=\frac{-\frA_i\kappa_i+\sum_{j\ne i}\frB_{ij}\kappa_j}{q}\ge0,
\end{equation*}
where the last inequality uses \eqref{eq:Acondition}, \eqref{eq:B-factorization}, $q>0$ and $\kappa_i>0$.

Apply the same calculation to $M_{\widehat{k}}=P_{\widehat{k}}+
\kappa_{\widehat{k}}\kappa_{\widehat{k}}^T$, with $\widehat{k}=\{i,j,l\}$.
Then 
\begin{equation*}
b^{(k)}=M_{\widehat{k}}^{-1}\kappa_{\widehat{k}}
=\frac{\adj(P_{\widehat{k}})\kappa_{\widehat{k}}}{Q_{\widehat{k}}}.
\end{equation*}
This implies
\begin{equation*}
Q_{\widehat{k}}b_l^{(k)}
=\kappa_i(\eta_{il}+\eta_{ij}\eta_{jl})
 +\kappa_j(\eta_{jl}+\eta_{ij}\eta_{il})
 +\kappa_l(1-\eta_{ij}^2)\ge0,
\end{equation*}
where the last inequality uses \eqref{eq:facecondition} and $-1<\eta_{ij}\le1$.
Since $Q_{\widehat{k}}>0$ by \eqref{eq:principal-minors}, we obtain $b_l^{(k)}\ge0$.
\end{proof}

\begin{remark}\label{Rmk: 1}
For admissible tetrahedra, Lemma~\ref{lem:face_signs} allows $\eta$ to be negative, which generalizes \cite[Lemma~3.9(a),(b)]{HXZ}. 
In Thurston's non-obtuse sphere packings, \eqref{eq:Acondition} has a simple expression in terms of intersection angles.
Let $\varepsilon\equiv1$, and let $\alpha,\beta,\gamma\in[0,\pi/2]$ be the three intersection angles
on the face opposite $d$. Then
\begin{equation*}
\begin{aligned}
\frA_d
&=-1+\cos^2\alpha+\cos^2\beta+\cos^2\gamma
  +2\cos\alpha\cos\beta\cos\gamma\\
&=4\cos\frac{\alpha+\beta+\gamma}{2}
   \cos\frac{-\alpha+\beta+\gamma}{2}
   \cos\frac{\alpha-\beta+\gamma}{2}
   \cos\frac{\alpha+\beta-\gamma}{2}.
\end{aligned}
\end{equation*}
The last three factors are nonnegative, and can vanish only when $\alpha+\beta+\gamma=\pi$. 
Hence $\frA_d\le0$ is equivalent to $\alpha+\beta+\gamma\ge\pi$. 
\end{remark}

\begin{corollary}\label{cor:negative-definiteness}
Assume \eqref{eq:edgecondition} and \eqref{eq:facecondition}. At an admissible parameter $f^*$, suppose that every tetrahedron $\sigma$ satisfies at least one of the following conditions.
\begin{enumerate}
\item[(i)] It is generalized well-centered.
\item[(ii)] Its four face cofactors satisfy $\frA_i\le0$.
\item[(iii)] Its vertex weights equal $1$ and its six edge weights have a common value $\tau_\sigma\in[0,1]$.
\end{enumerate}
Then $\Lambda_x^\sigma(f^*)$ and $\Lambda_f^\sigma(f^*)$ are negative definite for every $\sigma$.
\end{corollary}
\begin{proof}
Lemma~\ref{lem:positive_weights} and Remark~\ref{rem:generalized-well-centered} prove (i). Lemma~\ref{lem:face_signs} shows that (ii) implies (i). 
In case (iii), the variables $x_i$ are the radii $r_i$ by \eqref{eq:x}, and the common intersection angle on $\sigma$ equal $\arccos\tau_\sigma\in[0,\pi/2]$. 
The restricted matrix $\Lambda_x^\sigma$ is therefore the matrix in \cite[Lemma~3.11 and Appendix~A]{HXZ}, which is negative definite on the admissible radius domain. 
Equation~\eqref{eq:f5} further gives $\Lambda_f^\sigma<0$.
\end{proof}

\section{Curvature and local rigidity}\label{sec:rigidity}

The second variation of the Hilbert--Einstein functional contains two terms. Corollary~\ref{cor:negative-definiteness} determines the sign of the angle term. The other term contains the Hessian of each edge length, multiplied by its edge curvature.

\subsection{The Hessian of an edge length}

\begin{proposition}\label{prop:edgehessian}
For an edge $\{i,j\}$ of positive length, set $\Delta_{ij}=\varepsilon_i\varepsilon_j-\eta_{ij}^2$. In the coordinates \eqref{eq:x},
\begin{equation}\label{eq:edgehessian}
\Hess_{(x_i,x_j)}\ell_{ij}
=\frac{\Delta_{ij}}{\sinh^3\ell_{ij}}
\begin{pmatrix}
\cosh \ell_{ij}\,s_j^2&-s_is_j\\
-s_is_j&\cosh \ell_{ij}\,s_i^2
\end{pmatrix}.
\end{equation}
This Hessian is positive definite if $\Delta_{ij}>0$, zero if $\Delta_{ij}=0$, and negative definite if $\Delta_{ij}<0$.
\end{proposition}
\begin{proof}
For this calculation, write $g=\cosh \ell_{ij}$, and use subscripts on $g$ to denote differentiation with respect to $x_i,x_j$.
Equations~\eqref{eq:f3} and \eqref{eq:coordinate_derivatives} give
\begin{equation}\label{eq:edge-g-derivatives}
\begin{aligned}
g_i&=\varepsilon_i s_ic_j+\eta_{ij}c_is_j,&
g_{ii}&=\varepsilon_i g,\\
g_j&=\varepsilon_j s_jc_i+\eta_{ij}c_js_i,&
g_{ij}&=\varepsilon_i\varepsilon_j s_is_j+\eta_{ij}c_ic_j.
\end{aligned}
\end{equation}
Differentiating $\ell_{ij}=\arcosh g$ twice yields
\begin{equation*}
\begin{aligned}
\frac{\partial^2 \ell_{ij}}{\partial x_i^2}
&=\frac{g_{ii}(g^2-1)-gg_i^2}{\sinh^3\ell_{ij}}
=\frac{g[\varepsilon_i(g^2-1)-g_i^2]}{\sinh^3\ell_{ij}},\\
\frac{\partial^2 \ell_{ij}}{\partial x_i\partial x_j}
&=\frac{g_{ij}(g^2-1)-gg_ig_j}{\sinh^3\ell_{ij}}.
\end{aligned}
\end{equation*}
Using $c_a^2-\varepsilon_a s_a^2=1$, we obtain
\begin{align*}
\varepsilon_i(g^2-1)-g_i^2
&=\varepsilon_i(c_i^2-\varepsilon_i s_i^2)c_j^2-\varepsilon_i
 +\eta_{ij}^2s_j^2(\varepsilon_i s_i^2-c_i^2)\\
&=\varepsilon_i(c_j^2-1)-\eta_{ij}^2s_j^2
 =\Delta_{ij}s_j^2,\\
gg_{ij}-g_ig_j
&=\eta_{ij}(c_i^2-\varepsilon_i s_i^2)
                  (c_j^2-\varepsilon_j s_j^2)
 =\eta_{ij},\\
g_{ij}(g^2-1)-gg_ig_j
&=g(gg_{ij}-g_ig_j)-g_{ij}
 =\eta_{ij}g-g_{ij}
 =-\Delta_{ij}s_is_j.
\end{align*}
Together with the diagonal identity obtained by interchanging $i$ and $j$, these formulas prove \eqref{eq:edgehessian}.
The matrix in parentheses has positive diagonal entries and determinant $s_i^2s_j^2\sinh^2\ell_{ij}>0$.
\end{proof}

The Hessian in the parameters $f$ has an additional diagonal term from the change of variables. 
This term yields edge-length convexity even when $\Delta_{ij}<0$ in \eqref{eq:edgehessian}.

\begin{proposition}\label{prop:edge-f-convex}
Assume \eqref{eq:edgecondition} on $\{i,j\}$ and suppose $\eta_{ij}\ge0$. 
Then $\Hess_{(f_i,f_j)}\ell_{ij}$ is positive definite if at least one of $\varepsilon_i,\varepsilon_j$ equals $1$. 
If $\varepsilon_i=\varepsilon_j=0$, the Hessian is positive semidefinite of rank one.
\end{proposition}
\begin{proof}
Let $U_{ij}=\diag\left(\frac{s_i}{c_i},\frac{s_j}{c_j}\right)$. 
Differentiating \eqref{eq:coordinate_derivatives} gives 
\begin{equation*}
\frac{d^2x_a}{df_a^2}
=\frac{d}{df_a}\left(\frac{s_a}{c_a}\right)
=\frac{s_a(c_a^2-\varepsilon_a s_a^2)}{c_a^3}
=\frac{s_a}{c_a^3},\qquad a=i,j.
\end{equation*}
Thus
\begin{equation}\label{eq:edge-f-coordinate-change}
\Hess_{(f_i,f_j)}\ell_{ij}
=U_{ij}\Hess_{(x_i,x_j)}\ell_{ij}U_{ij}
+\diag\left(\frac{s_i}{c_i^3}\frac{\partial\ell_{ij}}{\partial x_i},
             \frac{s_j}{c_j^3}\frac{\partial\ell_{ij}}{\partial x_j}\right).
\end{equation}
Write $g=\cosh\ell_{ij}$ and $S_0=\sinh\ell_{ij}$. From \eqref{eq:edgehessian} and \eqref{eq:edge-g-derivatives},
\begin{equation}\label{eq:f19}
\begin{aligned}
\frac{\partial^2\ell_{ij}}{\partial f_i^2}
&=\frac{c_i\Delta_{ij}s_i^2s_j^2 g
 +(\varepsilon_i s_i^2c_j+\eta_{ij}s_is_jc_i)S_0^2}{c_i^3 S_0^3},\\
\frac{\partial^2\ell_{ij}}{\partial f_i\partial f_j}
&=-\frac{\Delta_{ij}s_i^2s_j^2}{c_ic_jS_0^3}.
\end{aligned}
\end{equation}
To compute the determinant, put
\[
a=\varepsilon_i s_i^2,\quad b=\varepsilon_j s_j^2,\quad
z=\eta_{ij}s_is_j,\quad \gamma=c_ic_j,\quad
\theta=a+b+2ab,\quad \omega=ab-z^2 .
\]
Then $g=\gamma+z$, $\gamma^2=(1+a)(1+b)$, and $a,b,z\ge0$. Condition~\eqref{eq:edgecondition} implies $ab>0$ or $z>0$. 
With $\mu_i=\frac{a\gamma}{1+a}+z$ and $\mu_j=\frac{b\gamma}{1+b}+z$, equation~\eqref{eq:f19} becomes
\begin{equation*}
\Hess_{(f_i,f_j)}\ell_{ij}
=\frac1{S_0^3}
\begin{pmatrix}
\frac{\omega g+\mu_iS_0^2}{c_i^2}&-\frac{\omega}{\gamma}\\
-\frac{\omega}{\gamma}&\frac{\omega g+\mu_jS_0^2}{c_j^2}
\end{pmatrix}.
\end{equation*}
Both diagonal entries are positive. 
Indeed, $\mu_i,\mu_j\ge z$ and $\omega g+zS_0^2=\gamma(ab+z^2)+z\theta>0$.
For the determinant, first observe that
\begin{equation*}
\mu_i+\mu_j=\frac{\theta}{\gamma}+2z,
\qquad
\mu_i\mu_j=ab+\frac{z\theta}{\gamma}+z^2=\omega+2z^2+\frac{z\theta}{\gamma}.
\end{equation*}
Consequently,
\begin{align*}
\det\Hess_{(f_i,f_j)}\ell_{ij}
=\frac{\omega^2+\omega g(\mu_i+\mu_j)+\mu_i\mu_jS_0^2}
 {\gamma^2S_0^4}
=\frac{(\theta+2\gamma z)(2\gamma ab+z\theta)}{\gamma^3S_0^4}.
\end{align*}
If $a,b>0$, both factors $\theta+2\gamma z$ and $2\gamma ab+z\theta$ are positive. If exactly one of $a,b$ is positive, then $z>0$ by \eqref{eq:edgecondition}, and both factors are again positive. 
In either case, the Hessian is positive definite. 
If $a=b=0$, equation~\eqref{eq:f19} gives
\begin{equation*}
\Hess_{(f_i,f_j)}\ell_{ij}=\frac{z^2}{S_0^3}
\begin{pmatrix}1&1\\1&1\end{pmatrix}.
\end{equation*}
Here $z>0$, so the kernel is spanned by $(1,-1)$.
\end{proof}

\begin{remark}
Thomas proved edge-length convexity for multiplicative structures and for sphere packings with $\varepsilon_i=\varepsilon_j=1$ and $0<\eta_{ij}\le1$ \cite[Proposition~37, pp.~96--99]{Thomas}. Proposition~\ref{prop:edge-f-convex} also covers mixed vertex weights and all nonnegative edge weights allowed by \eqref{eq:edgecondition}.
\end{remark}

\subsection{The second variation and the curvature maps}

Define the Hilbert--Einstein functional on the admissible space $\Omega$ by
\begin{equation*}
\calF=\sum_{e\in E}K_e\ell_e-2\sum_{\sigma\in T}\Vol(\sigma).
\end{equation*}
This agrees with Thomas's functional under the conversion $K_e^{\rm Th}=\ell_eK_e$; see \cite[Definitions~21--22 and Propositions~35--36]{Thomas}.
By \eqref{eq:edge-curvature} and the Schl\"afli formula \eqref{eq:schlafli},
\begin{equation}\label{eq:HE-first-variation}
\begin{aligned}
d\calF
&=\sum_{e\in E}K_e\,d\ell_e+\sum_{e\in E}\ell_e\,dK_e-2\sum_{\sigma\in T}d\Vol(\sigma)\\
&=\sum_{e\in E}K_e\,d\ell_e-\sum_{\sigma\in T}\sum_{e\in E(\sigma)}\ell_e\,d\beta_e^\sigma
 +\sum_{\sigma\in T}\sum_{e\in E(\sigma)}\ell_e\,d\beta_e^\sigma\\
&=\sum_{e\in E}K_e\,d\ell_e.
\end{aligned}
\end{equation}
Taking the $x_i$ component gives
\begin{equation}\label{eq:scalar}
\calK_i^{(x)}=\frac{\partial\calF}{\partial x_i}
=\sum_{j\sim i}K_{ij}\frac{\partial \ell_{ij}}{\partial x_i}
=\sum_{j\sim i}K_{ij}
\frac{\varepsilon_i s_ic_j+\eta_{ij}c_is_j}{\sinh \ell_{ij}}.
\end{equation}
When $\varepsilon\equiv1$ and $\eta_{ij}=\cos\Phi_{ij}\in[0,1]$, the coordinates $x_i$ are the radii $r_i$, and \eqref{eq:scalar} agrees with \cite[Definition~1.3]{HXZ}.

To specify the global matrix assembly, let $\rho_\sigma:\mathbb R^V\to\mathbb R^\sigma$ be the restriction map to the vertices of $\sigma$.
For each tetrahedron, use $D^\sigma,J^\sigma,\Lambda_x^\sigma$ as in \eqref{eq:f2} and \eqref{eq:compressed}.
The pullback of the local form $\Lambda_x^\sigma$ to $\mathbb R^V$ has matrix $\rho_\sigma^T\Lambda_x^\sigma\rho_\sigma$. 
Since $\ell_e$ depends only on its two endpoints, its derivative with respect to any other
vertex coordinate is zero. 
Differentiating \eqref{eq:HE-first-variation} in $x$ gives, for $a,b\in V$,
\begin{align*}
\frac{\partial^2\calF}{\partial x_a\partial x_b}
&=\sum_{e\in E}\frac{\partial\ell_e}{\partial x_a}\frac{\partial K_e}{\partial x_b}
 +\sum_{e\in E}K_e\frac{\partial^2\ell_e}{\partial x_a\partial x_b}\\
&=-\sum_{\sigma\in T}\sum_{e,e'\in E(\sigma)}
\frac{\partial\ell_e}{\partial x_a}J^\sigma_{e,e'}\frac{\partial\ell_{e'}}{\partial x_b}
 +\sum_{e\in E}K_e\frac{\partial^2\ell_e}{\partial x_a\partial x_b}.
\end{align*}
Consequently, by \eqref{eq:compressed} and \eqref{eq:edgehessian},
\begin{equation}\label{eq:fullHessian}
\Hess_x\calF
=-\sum_{\sigma\in T}\rho_\sigma^T\Lambda_x^\sigma\rho_\sigma
+\sum_{\{i,j\}\in E}\frac{K_{ij}\Delta_{ij}}{\sinh^3\ell_{ij}}
\begin{pmatrix}
\cosh\ell_{ij}\,s_j^2&-s_is_j\\
-s_is_j&\cosh\ell_{ij}\,s_i^2
\end{pmatrix}_{ij}.
\end{equation}
Here the subscript $ij$ extends the block by zero outside rows and columns $i,j$.

Write $\calK^{(f)}=\nabla_f\calF$.
Equation \eqref{eq:coordinate_derivatives} gives
\begin{equation}\label{eq:scalar_f}
\calK_i^{(f)}=\frac{s_i}{c_i}\calK_i^{(x)}.
\end{equation}
Set $U=\diag_{i\in V}\left(\frac{s_i}{c_i}\right)$. 
Differentiating \eqref{eq:scalar_f} yields
\begin{equation}\label{eq:Hessian-coordinate-change}
\Hess_f\calF
=U\Hess_x\calF U+\diag_{i\in V}\left(\frac{s_i}{c_i^3}\calK_i^{(x)}\right).
\end{equation}
In particular,
\begin{equation*}
U^{-1}(\Hess_f\calF)U^{-1}
=\Hess_x\calF+\diag_{i\in V}\!\left(\frac{\calK_i^{(x)}}{s_ic_i}\right).
\end{equation*}
Direct differentiation of \eqref{eq:HE-first-variation} in $f$ also gives
\begin{equation}\label{eq:full-f-Hessian}
\Hess_f\calF=-\sum_{\sigma\in T}\rho_\sigma^T\Lambda_f^\sigma\rho_\sigma
+\sum_{e\in E}K_e\Hess_f\ell_e .
\end{equation}

Theorem \ref{thm:scalar_rigidity} follow from the following theorem.

\begin{theorem}\label{thm:scalar-hessian}
Suppose the hypotheses of Corollary~\ref{cor:negative-definiteness} hold at $f^*\in\Omega$, and write $x^*=x(f^*)$.
\begin{enumerate}[label=\textup{(\alph*)}]
\item If $K_{ij}(f^*)\Delta_{ij}\ge0$ on every edge, then $\Hess_x\calF(x^*)$ is positive definite. The maps $x\mapsto\calK^{(x)}(x)$ and $f\mapsto\calK^{(x)}(x(f))$ are local diffeomorphisms at $x^*$ and $f^*$, respectively. If also $\calK_i^{(x)}(x^*)\ge0$ at every vertex, then $\Hess_f\calF(f^*)$ is positive definite and $\calK^{(f)}$ is a local diffeomorphism at $f^*$.
\item If $K_{ij}(f^*)\ge0$ and $\eta_{ij}\ge0$ on every edge, then $\Hess_f\calF(f^*)$ is positive definite and $\calK^{(f)}$ is a local diffeomorphism at $f^*$.
\end{enumerate}
\end{theorem}
\begin{proof}
Corollary~\ref{cor:negative-definiteness} gives $\Lambda_x^\sigma(f^*)<0$ and $\Lambda_f^\sigma(f^*)<0$ for every tetrahedron. 
Since every vertex belongs to a tetrahedron, every nonzero $z\in\R^V$ has a nonzero restriction $\rho_\sigma z$ for some $\sigma$. 
Thus
\begin{equation}\label{eq:global-strict-positivity}
-\sum_{\sigma\in T}(\rho_\sigma z)^T\Lambda_x^\sigma(\rho_\sigma z)>0,
\qquad
-\sum_{\sigma\in T}(\rho_\sigma z)^T\Lambda_f^\sigma(\rho_\sigma z)>0.
\end{equation}

In part~\textup{(a)}, Proposition~\ref{prop:edgehessian} shows that every edge contribution in \eqref{eq:fullHessian} is positive semidefinite. 
Together with \eqref{eq:global-strict-positivity} this gives $\Hess_x\calF(x^*)>0$. 
Since $D_x\calK^{(x)}=\Hess_x\calF$, applying the inverse function theorem to $\calK^{(x)}$ gives the first local diffeomorphism.
The map $f\mapsto x$ is a diffeomorphism, so the same local conclusion holds for the composition $f\mapsto\calK^{(x)}(x(f))$.
If $\calK_i^{(x)}(x^*)\ge0$ for all $i$, the additional diagonal term in \eqref{eq:Hessian-coordinate-change} is positive semidefinite. 
Thus $\Hess_f\calF(f^*)>0$, and the inverse function theorem applies to $\calK^{(f)}$ as well.

In part \textup{(b)}, Proposition~\ref{prop:edge-f-convex} gives $K_e\Hess_f\ell_e\ge0$ at $f^*$ for every $e$. Equations~\eqref{eq:full-f-Hessian} and \eqref{eq:global-strict-positivity} give $\Hess_f\calF(f^*)>0$. In both cases $D_f\calK^{(f)}=\Hess_f\calF$, so the asserted local diffeomorphism follows from the inverse function theorem. 
\end{proof}

\begin{remark}
For Thurston's sphere packings, $x_i=r_i$ and $\Delta_{ij}=\sin^2\Phi_{ij}$. 
If $\theta_{ij}$ is the angle between the sides of lengths $r_i$ and $\ell_{ij}$ in the triangle of side lengths $r_i,r_j,\ell_{ij}$, the hyperbolic cosine law gives $\frac{\partial\ell_{ij}}{\partial r_i}=\cos\theta_{ij}$ (with $\theta_{ij}=0$ at tangency). 
Thus \eqref{eq:scalar} is the curvature of \cite[Definition~1.3]{HXZ}, and Theorem \ref{thm:scalar-hessian}(a) gives the sign condition $K_{ij}\sin^2\Phi_{ij}\ge0$ of \cite[Theorem~4.1]{HXZ}. 
Equation \eqref{eq:Hessian-coordinate-change} gives the corresponding correction in the coordinates $f_i=\log\sinh r_i$.
\end{remark}

\begin{remark}
Theorem~\ref{thm:scalar-hessian}\textup{(b)} generalizes Thomas's Proposition~38.
For sphere packings and multiplicative structures, Thomas proves convexity of the Hilbert--Einstein functional $\calF$ at an acute, well-centered metric with nonnegative edge curvature under the additional inequalities
\begin{equation}\label{eq:f21}
(\tanh d_{ik}+\tanh d_{ki})\cos\theta_i^{jk}>\tanh d_{ij}
\end{equation}
for every ordered triple in a face \cite[Definition~25 and Proposition~38, pp.~100--102]{Thomas}. 
His positive signed heights imply Corollary~\ref{cor:negative-definiteness}\textup{(i)} by Remark \ref{rem:generalized-well-centered}. 
Under the weight hypotheses of Theorem \ref{thm:scalar-hessian}\textup{(b)}, nonnegative heights already suffice, and an acute metric hypothesis and the inequalities \eqref{eq:f21} can be dropped.
\end{remark}

The following argument proves both the infinitesimal and local assertions of Theorem~\ref{thm:Ricci}.

\begin{theorem}\label{thm:edge-rigidity-proof}
Under the hypotheses of Corollary~\ref{cor:negative-definiteness} at $f^*\in\Omega$, the differential of $\mathbf K=(K_e)_{e\in E}$ is injective at $f^*$, and $\mathbf K$ is injective on a neighborhood of $f^*$.
\end{theorem}
\begin{proof}
All derivatives below are evaluated at $f^*$.
Let $\dot x=U\dot f$, and let $\dot \ell$ be the induced variation of edge lengths.
For each tetrahedron, its restriction satisfies $\dot \ell^\sigma=(D^\sigma)^T\rho_\sigma\dot x$.
Differentiating \eqref{eq:edge-curvature} and using \eqref{eq:f2} and \eqref{eq:compressed}, we obtain
\begin{equation}\label{eq:f29}
\begin{aligned}
\sum_{e\in E}\dot \ell_e\dot K_e
&=-\sum_{e\in E}\sum_{\sigma\supset e}\dot \ell_e\dot\beta_e^\sigma
 =-\sum_{\sigma\in T}\sum_{e\in E(\sigma)}\dot \ell_e^\sigma
             \sum_{e'\in E(\sigma)}J^\sigma_{e,e'}\dot \ell_{e'}^\sigma\\
&=-\sum_{\sigma\in T}(\dot \ell^\sigma)^TJ^\sigma\dot \ell^\sigma
 =-\sum_{\sigma\in T}(\rho_\sigma\dot x)^T
           \Lambda_x^\sigma(\rho_\sigma\dot x).
\end{aligned}
\end{equation}
If $D_f\mathbf K(f^*)\dot f=0$, the left-hand side of \eqref{eq:f29} vanishes.
By \eqref{eq:global-strict-positivity}, the right-hand side of \eqref{eq:f29} is strictly positive unless $\dot x=0$.
Since $U$ is invertible, this implies $\dot f=0$.

Thus the differential $D_f\mathbf K(f^*)$ has rank $|V|$.
Choose $|V|$ edge-curvature components whose differentials form a nonsingular square minor.
The inverse function theorem makes the map formed by these components injective on a neighborhood of $f^*$.
The full map $\mathbf K$ is injective on the same neighborhood.
\end{proof}

\end{document}